\documentclass{amsart}
\usepackage{amsmath}
\usepackage{amssymb}
\usepackage{graphicx}
\usepackage{tikz}
\usepackage{color}
\usepackage{enumerate}
\usepackage{hyperref}
\newtheorem{theorem}{Theorem}[section]

\newtheorem{conjecture}{Conjecture}

\newtheorem{lemma}[theorem]{Lemma}
\newtheorem{corollary}[theorem]{Corollary}
\newtheorem{proposition}[theorem]{Proposition}
\theoremstyle{definition}

\begin{document}

\title[Linear groups over rings with rank conditions]{Linear groups over rings with rank conditions}

\maketitle
\begin{center}{LE VAN CHUA}\end{center}
\begin{center}	
	\tiny{(1) An Giang University, Vietnam\\(2) Vietnam National University, Ho Chi Minh City, Vietnam\\
		e-mail: lvchua.tag@moet.edu.vn\\
		ORCID: 0000-0002-2443-4300}
\end{center}

\begin{center} {BUI XUAN HAI\footnote{Corresponding author}}
\end{center}
\begin{center}	
	\tiny{(1) Faculty of Mathematics and Computer Science, University of Science, Ho Chi Minh City, Vietnam\\(2) Vietnam National University, Ho Chi Minh City, Vietnam\\
		e-mail:  bxhai@hcmus.edu.vn\\
		ORCID: 0000-0002-4208-7883} 
\end{center} 	
\begin{abstract} Let $R$ be a ring and $n$ a positive integer. Let $G$ be a subgroup of the general linear group $\mathrm{GL}_n(R)$ of degree $n$ over $R.$ We investigate the structure of $G$ under the condition that its co-central rank is finite. Among results, we show that in case $R$ is a semiprimary ring, if $G$ is locally solvable of finite co-central, then $G$ is solvable. Also, if $G$ is locally generalized radical with finite co-central rank, then $G$ is solvable-by-finite. As an application, it is proved that $G$ is locally generalized radical of finite special rank if and only if $G$ is (poly-(locally cyclic))-by-finite. 
Besides, it is shown that every linear group over a $\mathrm{PI}$-algebra of finite co-central rank is (locally solvable)-by-finite.
\end{abstract}
\tableofcontents
\section{Introduction and preliminaries}\label{Intro}
	
Recall that a group $G$ is said to have \textit{finite special rank} $r(G)=r$ if there is a positive integer $r$ such that every finitely generated subgroup of $G$ can be generated by $r$ or fewer elements  and $r$ is the least integer with this property. If there is no such an integer $r$ then $G$ is said to have \textit{infinite special rank}, and we write $r(G)=\infty$. This concept of rank of groups was firstly introduced by A. I. Mal'cev in \cite{Pa_mal'cev_1948}, and it is now also referred to as the \textit{Pr\H ufer rank}. For more details and basic properties of groups with finite special rank we refer to the monograph \cite{Bo_Dixon_2017}. In \cite{Pa_SyTr_2001}, Y. P. Sysak and A. Tresch introduced the concept of the co-central rank of a group as follows: A group $G$ is said to have \textit{finite co-central rank $r_c(G)=s$} if there is a positive integer $s$ such that for every finitely generated subgroup $H$ of $G$, the central factor group $H/Z(H)$ can be generated by $s$ or fewer elements and $s$ is the least integer with this property. If no such an integer $s$ exists, then $G$ is said to have \textit{infinite co-central rank}, and we write $r_c(G)=\infty$. From the definition, it is clear that a group is abelian if and only if its co-central rank is $1$. Observe also that for any group $G$, we have $r_c(G)\le r(G)$. Hence, if the special rank of $G$ is finite then so is its co-central rank. The converse is not true in general. For instance, in \cite[Example]{Pa_SyTr_2001}, it was shown that there exists a meta-abelian group $G$ whose co-central rank is $2$, but $G$ has infinite special rank. Also, in~\cite[Example~2]{Pa_HaiChua_2025} there exists an abelian skew linear group $A$ of degree $2$ over the division ring of real quaternions $\mathbb{H},$ but the special rank of $A$ is infinite. For more information about the relations between the co-central rank and the special rank, we refer to~\cite{Pa_ChNaHa_24},~\cite{Pa_HaiChua_2025},~\cite{Pa_SyTr_2001},~\cite{Pa_Tr_2002}, and~\cite{Pa_Tr_2004}. Note that there exist some manners to say about groups with rank conditions. For instance, one can use the expression ``$G$ is a group with finite co-central rank" or ``$G$ is a group of finite co-central rank" to indicate that a group $G$ has finite co-central rank. In this paper, we use these expressions naturally, without any special notice. The main aim of this paper is to describe the structure of locally generalized radical groups with finite co-central rank. Firstly, let us recall some notions and terminologies we use in this paper. Let $H$ be a subgroup of a group $G$, and let $\gamma$ be an ordinal number. An \textit{ascending series} from $H$ to $G$ is the following sequence of subgroups
$$H=H_0\le H_1\le\cdots H_\alpha\le H_{\alpha+1}\le\cdots H_\gamma=G$$
such that $H_\alpha$ is normal in $H_{\alpha+1}$ and $H_\lambda=\bigcup_{\beta<\lambda}H_\beta$ for any limit ordinal $\lambda\le\gamma$. Every $H_\alpha$ is a \textit{term}, and every $H_{\alpha+1}/H_\alpha$ is a \textit{factor} of the series. If $H_\alpha$ is normal in $G$ for all $\alpha$ then we say that the series is an \textit{ascending normal series} from $H$ to $G$. In case $H=1$, we say simply about an \textit{ascending series} (resp., \textit{ascending normal series}) in $G$ instead of an  \textit{ascending series} (resp.,  \textit{ascending normal series}) from $1$ to $G$. A group $G$ is \textit{generalized radical} if $G$ has an ascending series whose factors all are either locally nilpotent or locally finite; $G$ is \textit{nearly radical} if $G$ has an ascending series whose factors all are either locally nilpotent or finite (see~\cite{Pa_KuOtSu_2016}). As it was noted in \cite{Bo_Dixon_2017}, in the past some authors have used a more restrictive definition of a generalized radical group, where the factors are locally nilpotent or finite (for instance, see \cite{Pa_BaHe_72} and \cite{Pa_Tr_2002}), which is now used to define a nearly radical group. To avoid any possible confusion for readers, we emphasize that some results we cite from \cite{Pa_Tr_2002} for generalized radical groups (according to author's use in this work) are exactly for nearly radical groups according to the terminology we use throughout our present paper. It is clear that the class of generalized radical groups includes all nearly radical groups, all radical groups (a group $G$ is \textit{radical} if it has an ascending series whose factors all are locally nilpotent), all locally nilpotent groups, all locally finite groups,  all hyperabelian groups (a group $G$ is \textit{hyperabelian} if it has an ascending normal series whose factors all are abelian), all hyperabelian-by-(locally finite) groups, all (locally solvable)-by-(locally finite) groups. From the facts, we see that the class of generalized radical groups is very large, and there exist suitable examples showing  that it properly contains various classes of groups we mentioned above. In particular, it properly contains the class of hyperabelian-by-finite groups. However, the situation is changed principally when we impose on the groups some rank conditions such as finite special rank or finite co-central rank. This fact serves partially as the motivation for our investigation in this work. 

Our present paper is organized as follows. Apart the first section, where some basic concepts and symbols are introduced, there are also four other sections. 

In Section \ref{S2}, we study the structure of locally radical groups with finite co-central rank. 
The main result of this section is Theorem~\ref{th:2.5}, which shows 
that every locally radical group of finite co-central rank is radical. This result has extended a theorem of B. I. Plotkin~\cite[16.3.1]{Pa_Plotkin_1958} which states that every locally radical group of finite special rank is radical (see also~\cite[Corollary 6.2.14]{Bo_Dixon_2017}).  

Section \ref{S3} is devoted to the study of the structure of locally generalized radical groups with finite co-central rank. From definitions, it is clear that every hyperabelian-by-finite group is generalized radical, and the converse may not be true. In 2001, Y. P. Sysak and A. Tresch \cite[Theorem~C]{Pa_SyTr_2001} showed that every locally (solvable-by-finite) group with finite co-central rank is hyperabelian-by-finite. Three years later, A. Tresch proved that the converse is also true. More exactly, he~\cite[Theorem~A]{Pa_Tr_2004} proved that if a group $G$ has finite co-central rank, then $G$ is locally (solvable-by-finite) if and only if $G$ is hyperabelian-by-finite. In 2016, L. A. Kurdachenko et al. \cite[Theorem~ SR]{Pa_KuOtSu_2016} proved that every locally generalized radical group with finite special rank is hyperabelian-by-finite. We broadly extend both these results by proving that every locally generalized radical group with finite co-central rank is hyperabelian-by-finite (see Theorem \ref{th:3.2}). This theorem plays an important role to characterize groups with finite co-central rank in Theorem \ref{th:3.3}. In particular, it is proved that if $G$ is a torsion-free locally generalized radical group of finite co-central rank, then $G$ is solvable-by-finite. As a consequence, if $G$ is a torsion-free group, then $G$ is locally generalized radical of finite special rank if and only if $G$ is (poly-(locally cyclic))-by-finite (see Corollary~\ref{cor:3.6}). 

In Section \ref{S4}, we study the structure of skew linear groups with finite co-central rank. This problem was firstly studied in our recently published paper~\cite{Pa_ChNaHa_24}. The result in \cite[Theorem~3.5]{Pa_ChNaHa_24} shows that if $G$ is a locally nearly radical skew linear group with finite co-central rank, then $G$ contains a  solvable normal subgroup $N$ of finite co-central rank such that the quotient group $G/N$ is finite. Also, \cite[Theorem~3.7]{Pa_ChNaHa_24} shows that a skew linear group $G$ is locally generalized radical with finite special rank if and only if $G$ contains a solvable normal subgroup $S$ with finite special rank such that the quotient group $G/S$ is finite. In this section, we shall broadly extend these results. More precisely, we prove that every locally generalized radical skew linear group of finite co-central rank is solvable-by-finite (see Theorem \ref{th:4.2}). It is also proved that $G$ is a locally generalized radical skew linear group of finite special rank if and only if $G$ is (poly-(locally cyclic))-by-finite (see Theorem~\ref{th:4.4}). 

In Section \ref{S5}, we investigate the structure of the multiplicative groups of division rings with finite special rank. We prove that the multiplicative group $D^*$ of a division ring $D$ has finite special rank if and only if $D$ is a locally finite field (see Theorem~\ref{th:5.5}). Since any finite group is of finite special rank, we re-obtain the classical Wedderburn's theorem stating that any finite division ring is a field. The case when $D^*$ has finite co-central rank appears to be more complex, and we pose here some more general conjecture to study.
\begin{conjecture}\label{conj:1} Let $G$ be an almost subnormal subgroup of the multiplicative group $D^*$ of a division ring $D.$ If $G$ has finite co-central rank, then $G$ is central.
\end{conjecture}
In Section \ref{S5}, we show that Conjecture~\ref{conj:1} holds for weakly locally finite division rings (see Theorem~\ref{th:5.10}). Recall that according to B. Hartley \cite{Pa_Hartley_1989}, a subgroup $H$ of a group $G$ is said to be \textit{almost subnormal} if there exists in $G$ a finite sequence of subgroups 
$$H=H_0\le H_1\le\dots\le H_n=G$$
such that for any $0\le i\le n-1$, either $H_i\triangleleft H_{i+1}$ or $[H_{i+1}: H_i]$ is finite. 

Section \ref{S6} is devoted to the study of linear groups over left semisimple rings. Let $R$ be a left semisimple ring, $n$ a positive integer, and $\mathrm{GL}_n(R)$ the general linear group of degree $n$ over $R$. Using results obtained in the previous section, we have successfully characterized the structure of locally generalized radical subgroups with finite co-central rank of the group $\mathrm{GL}_n(R)$. In fact, let $G$ be a locally generalized radical subgroup of $\mathrm{GL}_n(R)$. We prove that if $G$ has finite co-central rank, then $G$ contains a solvable normal subgroup $H$ with finite co-central rank such that the quotient group $G/H$ is finite. Also, we show that $G$ has finite special rank if and only if $G$ contains a  solvable normal subgroup $H$ of finite special rank such that $G/H$ is finite (equivalently, $G$ is (poly-(locally cyclic))-by-finite) (see Theorem~\ref{th:6.7}). An another result of this section shows that for $n\ge 2$, the group $\mathrm{GL}_n(R)$ has finite co-central rank if and only if it is finite. Also, if $\mathrm{GL}_1(R)$ has finite special rank then it is abelian-by-finite (see Theorem \ref{th:6.3}). The similar result as in Theorem \ref{th:6.7} is obtained in Section \ref{S7} for linear groups over semiprimary rings (see Theorem \ref{th:7.11}). Recall that a ring $R$ is called \textit{semiprimary} if its Jacobson radical $J(R)$ is nilpotent and the factor ring $R/J(R)$ is semisimple, or, equivalently, $R/J(R)$ is left artinian. 

In Section \ref{S8}, we study linear groups over locally finite algebras over fields with finite co-central rank. Let $G$ be a subgroup of the general linear group $\mathrm{GL}_n(A)$ of degree $n\ge 1$ over a locally finite algebra $A$. We prove that if $G$ has finite co-central rank, then $G$ must be (locally solvable)-by-finite (see Theorem \ref{th:8.1}). If $G$ is finitely generated irreducible then we prove that $G$ has finite co-central rank if and only if $G$ is polycyclic-by-finite (see Theorem \ref{th:8.7}).

Finally, in the last section, Section \ref{S9}, we study the same problem as in the previous section for linear groups over $\mathrm{PI}$-algebras. Recall that an algebra $A$ over a field $F$ is called a \textit{$\mathrm{PI}$-algebra} if there exists a nonzero polynomial 
$$f(x_1,x_2,\ldots, x_r)\in F[ x_1,x_2,\ldots,x_r]$$
such that $f(a_1,a_2,\ldots, a_r)=0$ for all $a_1,a_2,\ldots,a_r\in A.$ Let $A$ be a $\mathrm{PI}$-algebra over $F$, $n$ a positive integer, and $G$ a subgroup of the general linear group $\mathrm{GL}_n(A)$. We prove that if $G$ has finite co-central rank, then $G$ is (locally solvable)-by-finite. Additionally, if $G$ is torsion-free, then $G$ is solvable-by-finite (see Theorem~\ref{th:9.1}). Recall that an algebra $A$ over a field $F$ is said to be \textit{affine} if $A$ is generated as algebra by a finite number of elements, say $a_1, a_2, \ldots, a_n\in A$. In this case, we write $A=F\{a_1,a_2,\ldots, a_n\}$. Also, we show that every linear group $G$ of finite co-central rank over an algebraic affine $\mathrm{PI}$-algebra is solvable-by-finite, and that $G$ has finite special rank if and only if $G$ has a solvable normal subgroup $N$ of finite special rank such that $G/N$ is finite (see Theorem \ref{th:9.6}). It was also proved that $G$ has finite co-central rank if and only if $G$ has finite special rank provided that $G$ is a finitely generated irreducible group (see~ Corollary~\ref{cor:9.5}).

Throughout this paper, all  symbols and notations we use are standard and they are frequently used in the published literature. In particular, if $X$ is either a ring or a group then $Z(X)$ stands for the center of $X$; that is
$$Z(X)=\{x\in X\mid xy=yx \text{ for all } y\in X\}.$$
An element $x\in X$ is said to be \textit{central} if $x\in Z(X)$. A non-empty subset $S$ of $X$ is \textit{central} if every element of $S$ is central. Let $\mathcal{P}$ and $\mathcal{Q}$ be any group theoretic properties, and $G$ be a group. We say that $G$ is \textit{$\mathcal{P}$-by-$\mathcal{Q}$} if there exists in $G$ a normal subgroup $N$ satisfying the property $\mathcal{P}$ such that the factor group $G/N$ satisfies the property $\mathcal{Q}$. For instance, a group $G$ is \textit{hyperabelian-by-finite} if there exists a hyperabelian normal subgroup $N$ of $G$ such that the factor group $G/N$ is finite. Also, $G$ is said to be \textit{locally $\mathcal{P}$} if every its finitely generated subgroup satisfies the property $\mathcal{P}.$ For example, a group $G$ is \textit{locally (radical-by-finite)} if every its finitely generated subgroup is radical-by-finite. For a group $G$, in general, the symbol $G'$ stands for the derived subgroup of $G$; that is, $G'=[G,G]$. However, in some particular cases, we also use the traditional symbols, which are widely used as follows. Let $D$ be a division ring, and $n$ a positive integer. Then, $D'$ stands for the derived subgroup of the multiplicative group $D^*$ of $D$. Also, $\mathrm{PSL}'_n(D)$ and $\mathrm{PGL}'_n(D)$ are the derived subgroups of the projective special skew linear group $\mathrm{PSL}_n(D)$ and the projective general skew linear group $\mathrm{PGL}_n(D)$. Let $D$ be a division ring with center $F$. Recall that $D$ is said to be \textit{weakly locally finite} if for any finite subset $S$ of $D$, the division subring $F(S)$ generated by $S$ over $F$ is centrally finite (a division ring is \textit{centrally finite} if it is a finite-dimensional vector space over its center). If for any finite subset $S$ of $D$, $F(S)$ is a finite-dimensional vector space over $F$ then $D$ is called  \textit{locally finite}. It is known that every centrally finite division ring is locally finite, every locally finite division ring is weakly locally finite, and there are infinitely many weakly locally finite division rings that are not locally finite. For details of the proof of the last fact we refer to \cite[Theorem 3]{Pa_dbh_2019}.
\section{Locally radical groups}\label{S2}
In this section, we show that a locally radical group is radical provided that its co-central rank is finite (see Theorem~\ref{th:2.5}). 

\begin{lemma}\label{lem:2.1} Let $G$ be a group, $H\leq G$ and $N\triangleleft G.$ The following statements hold:
\begin{itemize}
\item [(1)] If $G$ is hyperabelian-by-finite, then so are $H$ and $G/N$.
\item [(2)] Suppose additionally that the subgroup $N$ is abelian. If the quotient group $G/N$ is hyperabelian-by-finite, then so is $G$. 
\end{itemize}
\end{lemma}
\begin{proof} 
	(1) Assume that $G$ is a hyperabelian-by-finite group, and $H$ is any subgroup of $G$. Let $K$ be a hyperabelian normal subgroup of $G$ such that $G/K$ is a finite group. Being a subgroup of a hyperabelian group $K$, $K\cap H$ is also hyperabelian group. Also, $K\cap H\triangleleft H$, and from the isomorphism 
	$$H/H\cap K\cong HK/K\leq G/K,$$ 
	it follows that $H/H\cap K$ is finite, and so $H$ is hyperabelian-by-finite.
	
	Now, assume that $N$ is a normal subgroup of $G$. Since the quotient group of any hyperabelian group is also hyperabelian group, from the isomorphism
	$$NK/N\cong K/(K\cap N),$$ it follows that $NK/N$ is a hyperabelian normal subgroup of $G/N$. Further, we have 
	$$(G/N)/(NK/N)\cong G/NK,$$ and $G/NK$ is finite because $G/K$ is finite. Hence, $G/N$ is hyperabelian-by-finite.
	
	(2) Assume additionally that $N$ is abelian. If $G/N$ is hyperabelian-by-finite, then there exists a hyperabelian normal subgroup of the group $G/N$, say, $M/N$ such that the quotient group $(G/N)/(M/N)$ is finite. From the isomorphism 
	$$G/M\cong (G/N)/(M/N),$$ it follows that $G/M$ is finite. On the other hand, it is clear that $M$ is hyperabelian, and so $G$ is hyperabelian-by-finite. 
\end{proof}
Recall that a group $G$ is called \textit{oversolvable} if it has an ascending normal series with locally nilpotent factors (see, e.g. \cite[Definition 4.3]{Pa_GuKu_06}). Observe that according to the terminologies used in \cite{Bo_Dixon_2017}, an oversolvable group is exactly a radical group (see \cite[page 12]{Bo_Dixon_2017}). According to \cite{Pa_Plotkin_1940}, in an arbitrary group $G$, there exists a unique maximal oversolvable normal subgroup denoted by $\widetilde{\eta}(G)$ and is called the \textit{oversolvable radical} of the group $G$. Moreover, $\mathrm{Ln}(G/\widetilde{\eta}(G))=1$, where for any group $G$, the notation $\mathrm{Ln}(G)$ denotes the Hirsch-Plotkin radical of $G$; that is, $\mathrm{Ln}(G)$ is a unique maximal locally nilpotent normal subgroup of $G$. In view of the definitions and the facts mentioned above, the following lemma is obvious.
\begin{lemma}\label{lem:2.2} Let $G$ be a group, $H\leq G$ and $N\triangleleft G.$ The following statements hold:
	\begin{itemize}
		\item [(1)] If $G$ is radical, then so is $H.$
		\item [(2)] $G$ is radical if and only if both $N$ and $G/N$ are radical.
		\item [(3)] $G$ has the oversolvable radical $\widetilde{\eta}(G)$ and $\mathrm{Ln}(G/\widetilde{\eta}(G))=1.$
	\end{itemize}
\end{lemma}
\begin{lemma}\label{lem:2.3} Let $G$ be a group, $H\leq G$ and $N\triangleleft G.$ The following statements hold:
	\begin{itemize}
		\item [(1)] If $G$ is radical-by-finite, then so are  $H$ and $G/N$.
		\item [(2)] If $N$ is radical and $G/N$ is radical-by-finite, then $G$ is radical-by-finite.
		\item [(3)]	If $G$ is finite-by-radical, then $G$ is radical-by-finite.
	\end{itemize}
\end{lemma}
\begin{proof}
	(1) Suppose that $G$ is a radical-by-finite group. Let $L$ be a radical normal subgroup of $G$ such that $G/L$ is finite. Then, $H\cap L$ is a radical normal subgroup of $H$, and $H/H\cap L\cong HL/L$ is a finite group, and so $H$ is radical-by-finite. Now, consider the quotient group $G/N$. Clearly, $LN/N$ is a normal subgroup of $G/N$, and the isomorphism 
	$$LN/N\cong L/(N\cap L)$$
	shows that $LN/N$ is a radical subgroup of $G/L$. Moreover, we have 
	$$(G/N)/(LN/N)\cong G/LN$$
	is a finite group because $G/N$ is finite. Hence, $G/N$ is a radical-by-finite group. 
	
	(2) Since $G/N$ is a radical-by-finite group, there exists a radical normal subgroup $K$ of $G$ containing $N$ such that $(G/N)/(K/N)$ is finite, and so $G/K$ is finite because
	$$G/K\cong (G/N)/(K/N).$$
	Hence, we conclude that $G$ is a radical-by-finite group.
	
	(3) Assume that $G$ is a finite-by-radical group. Let $T$ be a finite normal subgroup of $G$ such that $G/T$ is a radical group. Observe that the centralizer $C_G(T)$ of $T$ in $G$ is a normal subgroup of $G$, and $G/C_G(T)$ is isomorphic to a subgroup of $\mathrm{Aut}(T)$. Indeed, it is straightforward to check that $C_G(T)\triangleleft G$, and the assignment $g\mapsto \sigma_g$ defines an surjective homomorphism from $G$ to $\mathrm{Aut}(T)$ whose kernel is $C_G(T)$, where for a given $g\in G$, $\sigma_g: T\longrightarrow T$ is defined by $\sigma_g(t)=g^{-1}tg$ for any $t\in T$. Since $T$ is finite, $\mathrm{Aut}(T)$ is finite, and so $G/C_G(T)$ is a finite group. Now, observe that $C_G(T)\cap T=Z(T)$ is an abelian normal subgroup of $C_G(T)$, and   
	$$C_G(T)/Z(T)=C_G(T)/(C_G(T)\cap T)\cong C_G(T)T/T.$$
	Since $G/T$ is a radical group, its subgroup $C_G(T)T/T$ is also radical, which implies that $C_G(T)/Z(T)$ is radical, and so $C_G(T)$ is a radical group. Hence, we conclude that $G$ is a radical-by-finite group as desired to prove. 
\end{proof}
\begin{proposition}\label{pro:2.4} Let $N$ be a normal subgroup of a group $G.$ Then, the following statements hold:
	\begin{itemize}
		\item [(1)] If $N$ is radical-by-finite and $G/N$ is radical, then $G$ is radical-by-finite.
		\item [(2)] $G$ is radical-by-finite if and only if both $N$ and $G/N$ are radical-by-finite.
	\end{itemize}
\end{proposition}
\begin{proof} (1) Assume that $N$ is radical-by-finite and $G/N$ is radical. Let $A$ be a radical normal subgroup of $N$ such that $N/A$ is finite. Consider the oversolvable radical $\widetilde{\eta}(N/A)$ of the group $N/A$. Then, $\widetilde{\eta}(N/A)=S/A$ for some radical normal subgroup $S$ of $N$ containing $A$. For any $\varphi\in\mathrm{Aut}(N)$, we see that $\varphi(S)A/A$ is a radical normal subgroup of $N/A$, so $\varphi(S)A/A\le S/A$, which implies that $\varphi(S)\le S$. Hence, $S$ is a characteristic subgroup of $N$, and consequently, $S$ is normal in $G$. Now, we have $G/N\cong (G/S)/(N/S)$ is radical, and $N/S$ is finite, so according to Part (3) of Lemma~\ref{lem:2.3}, the quotient group $G/S$ is radical-by-finite, and so by Part (2) of Lemma~\ref{lem:2.3}, the group $G$ is radical-by-finite.

	(2) Assume that $G$ is radical-by-finite. Then, according to Part (1) of Lemma~\ref{lem:2.3}, both $N$ and $G/N$  are radical-by-finite. Conversely, assume that $N$ and $G/N$  both are radical-by-finite. Let $H$ be a normal subgroup of $G$ containing $N$ such that $H/N$ is a radical normal subgroup of $G/N$ and $(G/N)/(H/N)$ is finite. The isomorphism $G/H\cong (G/N)/(H/N)$ shows that $G/H$ is a finite group. Since $N$ is radical-by-finite and $H/N$ is radical, in view of Part (1), $H$ is radical-by-finite. As in the proof of Part (1), we choose a radical normal subgroup $S$ of $H$ such that $H/S$ is finite and $S$ is also normal in $G$. Now, we have $G/H\cong (G/S)/(H/S)$ is finite, and $H/S$ is finite, which implies that the quotient group $G/S$ is finite too. This shows that the group $G$ is radical-by-finite, and the proof of the theorem is now complete.
\end{proof}
\begin{theorem}\label{th:2.5} Let $G$ be a group of finite co-central rank. Then, the following conditions are equivalent:
	\begin{itemize}
		\item [(1)] $G$ is locally solvable.
		\item [(2)] $G$ is hyperabelian.	
		\item [(3)] $G$ is radical.
		\item [(4)] $G$ is locally radical.
	\end{itemize}
\end{theorem}
\begin{proof} According to~\cite[Theorem~ 3.31]{Pa_Tr_2002}, we only need to prove that $(4)$ implies that $(3).$ Indeed, assume that $(4)$ holds. Let $H$ be a finitely generated subgroup of $G$. Since $G$ is of finite co-central rank, by \cite[Lemma~ 3.1]{Pa_ChNaHa_24}, so is $H$. Therefore, $H$ is a finitely generated radical group of finite co-central rank. Thus, in view of \cite[Theorem 3.31]{Pa_Tr_2002}, $H$ is solvable, and so $G$ is locally solvable. Now, again by \cite[Theorem 3.31]{Pa_Tr_2002}, $G$ is a radical group. The proof of the theorem is now complete.
\end{proof}
\section{Locally generalized radical groups}\label{S3}
In this section, we show that a locally generalized radical group is hyperabelian-by-finite provided that its co-central rank is finite (see Theorem~\ref{th:3.2}). Also, we prove that if $G$ is a torsion-free group, then $G$ is locally generalized radical group of finite special rank if and only if $G$ is (poly-(locally cyclic))-by-finite (see Corollary~\ref{cor:3.6}).
\begin{proposition}\label{pro:3.1} If $G$ is a generalized radical group of finite co-central rank, then $G$ is hyperabelian-by-finite.
\end{proposition}
\begin{proof} Let
	$$1=H_0\le H_1\le\cdots H_\alpha\le H_{\alpha+1}\le\cdots H_\gamma=G$$ be an ascending series in $G$ whose factors are either locally nilpotent or locally finite. We proceed by transfinite induction on $\gamma.$ If $\gamma=1,$ then  $G$ is either locally nilpotent or locally finite. By applying \cite[Theorem C]{Pa_SyTr_2001} if the former case occurs, and \cite[Proposition~5.5]{Pa_SyTr_2001} if the latter case occurs, we conclude that $G$ is hyperabelian-by-finite.  
	
	Now, assume that $\gamma>1$. Recall that every subgroup of a group of finite co-central rank is a group of finite co-central rank (see \cite[Lemma 3.1]{Pa_ChNaHa_24}), 
	and every subgroup of a generalized radical group is also generalized radical group (see \cite[Lemma 2.1]{Pa_Chua-Hai_2026}). Hence, $H_\alpha$ is a generalized radical group of finite co-central rank for all $\alpha<\gamma$. Suppose by induction that $H_\alpha$ is hyperabelian-by-finite for all $\alpha<\gamma$. We now prove that the group $G=H_\gamma$ is hyperabelian-by-finite. There are two the following cases to examine:
	
	\medskip
	\textit{Case 1. $\gamma$ is a limit ordinal:}
	
	\medskip 
	Then, $G=\bigcup_{\alpha<\gamma}H_\alpha$. If $A$ is a finitely generated subgroup of $G$, then there exists an ordinal $\alpha<\gamma$ such that $A\subseteq H_\alpha$. By inductive hypothesis, $H_\alpha$ is hyperabelian-by-finite. By Lemma~\ref{lem:2.1}, $A$ is hyperabelian-by-finite, too. Let $S$ be a hyperabelian normal subgroup of $A$ such that $A/S$ is finite. According to Theorem~\ref{th:2.5}, $S$ is locally solvable. Being a subgroup of finite index of a finitely generated group, $S$ is itself a finitely generated, and so $S$ is solvable. Hence, $A$ is a solvable-by-finite group. Consequently, we conclude that $G$ is locally (solvable-by-finite). Now, in view of~\cite[Theorem C]{Pa_SyTr_2001}, $G$ is hyperabelian-by-finite, and the result follows.
	
	\medskip
	\textit{Case 2. $\gamma$ is not a limit ordinal:}
	
	\medskip
	Then, there exists an ordinal $\gamma-1$, and by inductive hypothesis, $H_{\gamma-1}$ is hyperabelian-by-finite. Let $N=H_{\gamma-1}$. Since $G$ has finite co-central rank, both $N$ and the quotient group $G/N$ have finite co-central rank. By Theorem~\ref{th:2.5}, it follows that $N$ is radical-by-finite. Assume that $G/N$ is locally nilpotent. Then, $G/N$ is radical, and according to Proposition~\ref{pro:2.4}, $G$ is radical-by-finite. By Theorem~\ref{th:2.5}, we get that $G$ is hyperabelian-by-finite. Now, suppose that $G/N$ is locally finite. According to~\cite[Proposition 5.5]{Pa_SyTr_2001}, $G/N$ is hyperabelian-by-finite. By Theorem~\ref{th:2.5}, $G/N$ is radical-by-finite, and in view of Proposition~\ref{pro:2.4}, $G$ is radical-by-finite. Again by Theorem~\ref{th:2.5}, $G$ is hyperabelian-by-finite.
	
	The proof of the proposition is complete.
\end{proof}
According to \cite[Theorem SR]{Pa_KuOtSu_2016}, if $G$ is a locally generalized radical group of finite special rank, then $G$ is  hyperabelian-by-finite (see also \cite[Theorem 6.2.12]{Bo_Dixon_2017}). Recall that $r_c(G)\le r(G)$ for any group $G$, and there exist groups of finite co-central rank having infinite special rank (for some example, see \cite[Example]{Pa_SyTr_2001}). Therefore, the following theorem reinforces the result stated above.
\begin{theorem}\label{th:3.2} Let $G$ be a group of finite co-central rank. If $G$ is locally generalized radical, then $G$ is hyperabelian-by-finite, and therefore $G$ is radical-by-finite. 
\end{theorem}
\begin{proof} Assume that $G$ is a locally generalized radical group of finite co-central rank. If $H$ is a finitely generated subgroup of $G,$ then $H$ is generalized radical of finite co-central rank. By Proposition~\ref{pro:3.1}, $H$ is hyperabelian-by-finite, and so by Theorem~\ref{th:2.5},  $H$ is (locally solvable)-by-finite. Since $H$ is finitely generated, it follows that $H$ is solvable-by-finite. Therefore, $G$ is locally (solvable-by-finite). Now, by~\cite[Theorem C]{Pa_SyTr_2001}, $G$ is hyperabelian-by-finite, and the proof of the theorem is complete.
\end{proof}
In~\cite{Pa_Ch_57}, V. S. Charin shows that torsion-free locally solvable groups of finite special rank are solvable. This result also holds for locally solvable groups of finite co-central rank (see~\cite[Theorem 3.19(b)]{Pa_Tr_2002}). Note also that locally solvable groups of finite special rank are not solvable in general (see~\cite[p.27]{Pa_Baer_1968}). Since every group of finite special rank is of finite co-central rank, it follows that there exists a locally solvable group $G$ of finite co-central rank, but not solvable. Combining Theorem~\ref{th:3.2} and Theorem~\ref{th:2.5}, we get the following main  theorem in this section. 
\begin{theorem}\label{th:3.3} Let $G$ be a group of finite co-central rank. Then, the following assertions are equivalent: 
	\begin{itemize}
		\item [(1)] $G$ is hyperabelian-by-finite.
		\item [(2)] $G$ is radical-by-finite.
		\item [(3)] $G$ is (locally solvable)-by-finite.
		\item [(4)] $G$ is (locally solvable)-by-(locally finite).
		\item [(5)] $G$ is locally (solvable-by-finite).
		\item [(6)] $G$ is locally (radical-by-finite).
		\item [(7)] $G$ is locally nearly radical.
		\item [(8)] $G$ is nearly radical.
		\item [(9)] $G$ is generalized radical.
		\item [(10)] $G$ is locally generalized radical.
	\end{itemize}
	Moreover, if one of these conditions is satisfied and the group $G$ is torsion-free, then $G$ is solvable-by-finite.
\end{theorem}
\begin{proof}
	$(1)\Rightarrow (2)$. If $G$ is hyperabelian-by-finite, then there exists a hyperabelian normal subgroup $N$ of $G$ such that $G/N$ is finite. By Theorem~\ref{th:2.5}, $N$ is radical, and (2) follows.
	
	$(2)\Rightarrow (3)$ follows from Theorem~\ref{th:2.5}.
	
	$(3)\Rightarrow (4)$. This is trivial.
	
	$(4)\Rightarrow (5)$. Suppose that $G$ is (locally solvable)-by-(locally finite). Then, there exists a locally solvable normal subgroup, say $N$ of $G$ such that $G/N$ is locally finite. Let $H$ be any finitely generated subgroup of $G$. From the isomorphism
	$$H/H\cap N\cong HN/N,$$
	it follows that $H/H\cap N$ is a finite group. Being a subgroup of finite index in a finitely generated group $H$, $H\cap N$ is itself finitely generated, and so it is solvable because $N$ is locally solvable. Hence, $H$ is solvable-by-finite, and we conclude that $G$ is locally (solvable-by-finite).
	
	$(5)\Rightarrow (6)\Rightarrow (7)$. This implications are trivial.
	
	$(7)\Rightarrow (8)$. Suppose that $(7)$ holds. If $H$ is a finitely generated subgroup of $G,$ then $H$ is a nearly radical group of finite co-central rank. By applying \cite[Theorem 4.19]{Pa_Tr_2002}, we conclude that $H$ is solvable-by-finite. Consequently, $G$ is locally (solvable-by-finite), and again by \cite[Theorem~4.19]{Pa_Tr_2002}, $G$ is nearly radical, and so $(8)$ follows.
	
	The implications $(8)\Rightarrow (9)\Rightarrow (10)$ are trivial by definitions. Finally, (10) implies (1) by Theorem \ref{th:3.2}.
	
	It remains to prove the last statement of the theorem. Thus, suppose additionally that $G$ is torsion-free. According to (3), there is a locally solvable normal subgroup, say $S$ of $G$ such that $G/S$ is finite. Since $G$ is torsion-free, so is $S$. Now, in view of \cite[Theorem 3.19(b)]{Pa_Tr_2002}, $S$ is solvable, and so the group $G$ is solvable-by-finite.
\end{proof}
In \cite{Pa_Su_71}, V. P. Shunkov proved that every locally finite group of finite special rank is (locally solvable)-by-finite. Later, Y. P. Sysak and A. Tresch extended this result for locally finite groups of finite co-central rank. Indeed, in \cite[Proposition 5.5]{Pa_SyTr_2001}, they proved that every such a group is hyperabelian-by-finite, and therefore by Theorem \ref{th:3.3}, it is (locally solvable)-by-finite. Recall that a group $G$ is called \textit{residually finite} if for every non-trivial element $a\in G,$ there exists a finite group $H$ and a homomorphism $\sigma: G\longrightarrow H$ such that $\sigma(a)$ is a non-trivial element in $H.$ In ~\cite{Pa_Hirsch_1946}, K. Hirsch showed that  polycyclic groups are residually finite. Consequently, every finitely generated nilpotent group is residually finite because it is polycyclic. Further, by Hirsch's result, in view of \cite[Proposition~ 2.2.12]{Bo_SilberCoor_2010}, it follows that polycyclic-by-finite groups are residually finite. In \cite{Pa_Hall_1959}, P. Hall gave a strong generalization of Hirsch's theorem by proving that every finitely generated abelian-by-nilpotent group is residually finite. The structure of residually finite groups of finite special rank were investigated by A. Lubotzky and A. Mann in~\cite{Pa_LuMa_89}, where they  proved (see \cite[Theorem 1]{Pa_LuMa_89}) that every residually finite group of finite special rank is a virtually locally solvable group, that is, it contains a locally solvable subgroup of finite index, and so it is (locally solvable)-by-finite. In 2001, Y. P. Sysak and A. Tresch~\cite[Lemma 7.1]{Pa_SyTr_2001} shows that every finitely generated residually finite group of finite co-central rank is solvable-by-finite and minimax. From the fact and together with Theorem~\ref{th:3.3}, we get that every residually finite group of finite co-central rank is (locally solvable)-by-finite. Here, we have a stronger result as follows.
\begin{theorem}\label{th:3.4} If $G$ is a locally (residually finite) group of finite co-central rank, then $G$ is (locally solvable)-by-finite. Additionally, if $G$ is torsion-free, then $G$ is solvable-by-finite.
\end{theorem}
\begin{proof} Assume that $H$ is a finitely generated subgroup of the group $G.$ Then, $H$ is a residually finite group of finite co-central rank. According to~\cite[Lemma~7.1]{Pa_SyTr_2001}, $H$ is solvable-by-finite. Hence, $G$ is locally (solvable-by-finite), and by Theorem~\ref{th:3.3}, $G$ is (locally solvable)-by-finite. The final assertion follows from Theorem~\ref{th:3.3}.
\end{proof}
\begin{theorem}\label{th:3.5} Let $G$ be a group. Then, $G$ is solvable-by-finite of finite special rank if and only if $G$ is (poly-(locally cyclic))-by-finite.
\end{theorem}
\begin{proof} Suppose that a group $G$ is solvable-by-finite of finite special rank. Then, $G$ contains a solvable normal subgroup, say $N$ of finite special rank such that $G/N$ is finite. According to~\cite[5.1.6]{Bo_Lennox_2004}, $N$ is poly-(locally cyclic), and so the group $G$ is poly-(locally cyclic)-by-finite. Conversely, suppose that $G$ is poly-(locally cyclic)-by-finite. Since every poly-(locally cyclic) group is solvable, $G$ is solvable-by-finite, and it remains to show that $G$ has finite special rank. To see this, assume that $N$ is a poly-(locally cyclic) normal subgroup of $G$ such that $G/N$ is finite. Since $N$ is poly-(locally cyclic), $N$ has a finite subnormal series $$1=N_0\triangleleft N_1\triangleleft N_2\triangleleft\cdots\triangleleft N_r=N$$ such that each $N_i/N_{i-1}$ is locally cyclic, and so $r(N_i/N_{i-1})=1.$ It follows that $N$ has the finite special rank with $r(N)\leq r.$ Now, by~\cite[Lemma 1]{Pa_ChBiHa_22}, $G$ has finite special rank.
\end{proof}
Combining Theorem~\ref{th:3.5} and Theorem~\ref{th:3.3}, we get the following result.
\begin{corollary}\label{cor:3.6} Let $G$ be a torsion-free group. Then, $G$ is locall generalized radical group of finite special rank if and only if $G$ is poly-(locally cyclic)-by-finite.
\end{corollary}
\section{Skew linear groups}\label{S4}

In this section, we study the structure of skew linear groups of finite co-central rank over a division ring $D$. Among results, we prove that  every locally generalized radical skew linear group of finite co-central rank is solvable-by-finite (Theorem~\ref{th:4.2}). This fact extends our previous results in~\cite[Theorems 3.5 and~3.7]{Pa_ChNaHa_24}.

It is clear from the definitions that every solvable group is hyperabelian, and every hyperabelian group is radical. However, in general, the converse is not true, even for skew linear groups of degree one. Indeed, \cite[1.4.13. Theorem]{Pa_ShWe_86} shows that there exists a torsion free residually solvable skew linear group $G=G_1\times G_2\times G_3$ in a locally finite  division ring $D$ such that $G_1$ is hyperabelian but not solvable; $G_2$ is radical but not hyperabelian; and that $G_3$ is locally solvable but not radical. Thus, $G_3$ is neither solvable nor hyperabelian. Also, the group $G$ is residually solvable but not solvable. The following proposition shows that these concepts are equivalent if we impose on groups the condition of finite co-central rank.
\begin{proposition}\label{pro:4.1} Let $D$ be a division ring, and $n$ a positive integer. Assume that $G$ is a subgroup of finite co-central rank in the general skew linear group $\mathrm{GL}_n(D).$ Then, the following assertions are equivalent:
	\begin{itemize}
		\item [(1)] $G$ is residually solvable.
		\item [(2)] $G$ is solvable.
		\item [(3)] $G$ is locally solvable.
		\item [(4)] $G$ is hyperabelian.
		\item [(5)] $G$ is radical.
		\item [(6)] $G$ is locally radical.
	\end{itemize}
\end{proposition}
\begin{proof} See~\cite[Corollary 3.4 and Theorem 3.15]{Pa_ChNaHa_24}.
\end{proof}
Note that in \cite[Theorem 3.5]{Pa_ChNaHa_24} it was shown that locally nearly radical skew linear groups of finite co-central rank are solvable-by-finite. The same result was obtained for locally generalized radical skew linear groups of finite special rank (see~\cite[Theorem 3.7]{Pa_ChNaHa_24}). The following theorem shows that the latter result remains true if the condition of finite special rank is replaced by the condition  of finite co-central rank.
\begin{theorem}\label{th:4.2} Let $D$ be a division ring, and $n$ a positive integer. If $G$ is a locally generalized radical subgroup of finite co-central rank in the general skew linear group $\mathrm{GL}_n(D),$ then $G$ contains a normal solvable subgroup $H$ of finite co-central rank such that the quotient group $G/H$ is finite. In particular, $G$ is solvable-by-finite.
\end{theorem}
\begin{proof} Assume that $G$ is a locally generalized radical subgroup of finite co-central rank. According to Theorem~\ref{th:3.2}, $G$ is hyperabelian-by-finite. Therefore, $G$ contains a normal hyperabelian subgroup $H$ such that $G/H$ is finite. Being a subgroup of a group of finite co-central rank, the subgroup $H$ has finite co-central rank. By Proposition~\ref{pro:4.1}, $H$ is solvable. Consequently, the group $G$ is solvable-by-finite. 
\end{proof}
Combining Theorems~\ref{th:4.2} and~\ref{th:3.3}, we get the following result.
\begin{corollary}\label{cor:4.3} Let $D$ be a division ring, and $n$ a positive integer. Assume that $G$ is a subgroup of finite co-central rank in the general skew linear $\mathrm{GL}_n(D).$ Then, the following assertions are equivalent: 
	\begin{itemize}
		\item [(1)] $G$ is solvable-by-finite.
		\item [(2)] $G$ is (locally solvable)-by-finite.
		\item [(3)] $G$ is (locally solvable)-by-(locally finite).
		\item [(4)] $G$ is locally (solvable-by-finite).
		\item [(5)] $G$ is hyperabelian-by-finite.
		\item [(6)] $G$ is radical-by-finite.
		\item [(7)] $G$ is locally (radical-by-finite).
		\item [(8)] $G$ is locally nearly radical.
		\item [(9)] $G$ is nearly radical.
		\item [(10)] $G$ is generalized radical.
		\item [(11)] $G$ is locally generalized radical.
	\end{itemize}
\end{corollary}
According to Theorem \ref{th:3.5}, a group $G$ is solvable-by-finite of finite special rank if and only if it is (poly-(locally cyclic)-by-finite. Theorem \ref{th:4.2} gives us some additional equivalent condition as follows.
\begin{theorem}\label{th:4.4} Let $D$ be a division ring, and $n$ a positive integer. Assume that $G$ is a subgroup of the general skew linear group $\mathrm{GL}_n(D).$ Then, the following conditions are equivalent:
\begin{itemize}
	\item [(1)] $G$ is solvable-by-finite of finite special rank.
	\item [(2)] $G$ is (poly-(locally cyclic))-by-finite.
	\item [(3)] $G$ is locally generalized radical of finite special rank. 
\end{itemize}	
\end{theorem}
\begin{proof} In view of Theorem \ref{th:3.5} and the fact that every solvable-by-finite group is generalized radical, it suffices to show that (3) implies (1). Thus, assume that $G$ is locally generalized radical of finite special rank. Since $r_c(G)\le r(G)$, it follows from Theorem~\ref{th:4.2} that $G$ is solvable-by-finite, and (1) follows. 
\end{proof} 
We devote the remaining part of this section to investigate the structure of almost subnormal subgroups of finite co-central rank in general skew linear groups of degree $n\geq 2$.
\begin{lemma}\label{lem:4.5} Let $D$ be a division ring, and $n\geq 2$ an integer. Then, the following statements hold:
\begin{itemize}
\item [(1)] $\mathrm{SL}_n(D)$ has finite co-central rank if and only if $D$ is a finite field.
\item [(2)] The same conclusion for the groups $\mathrm{GL}_n(D)$, $\mathrm{PSL}_n(D)$, and $\mathrm{PGL}_n(D)$.
\end{itemize}
\end{lemma}
\begin{proof} Since the ``If part" is trivial, it remains to prove only the ``Only part".
	
	(1) Suppose that $\mathrm{SL}_n(D)$ has finite co-central rank. If $D$ is not a locally finite field, then by~\cite[4.5.1]{Pa_ShWe_86}, $\mathrm{SL}_n(D)$ contains a non-cyclic free subgroup. According to the result of~\cite[Theorem 2.5]{Pa_HaiChua_2025}, $\mathrm{SL}_n(D)$ has infinite co-central rank, a contradiction. Hence,  $D$ is a locally finite field, which implies that $\mathrm{SL}_n(D)$ is a locally finite group, and in view of~\cite[Theorem 3.13]{Pa_ChNaHa_24}, $\mathrm{SL}_n(D)$ is solvable-by-finite. Consequently,  by a result of~\cite[Lemma 2.4]{Pa_ChNaHa_24}, $D$ must be a finite field. 
	
	\medskip
	(2) If $\mathrm{GL}_n(D)$ has finite co-central rank, then $\mathrm{SL}_n(D)$ has finite co-central rank, too. Hence, in view of Part (1), the conclusion for the group $\mathrm{GL}_n(D)$ is immediate. 
	
	Now, assume that $\mathrm{PSL}_n(D)$ has finite co-central rank. We have to show that $D$ is a finite field. Suppose by contrary that $D$ is infinite. Then, $\mathrm{SL}_n(D)$ is infinite. If $D$ is a locally finite field, then $\mathrm{SL}_n(D)$ is a locally finite group, and so $\mathrm{PSL}_n(D)$ is a locally finite simple group. Hence, according to~\cite[Proposition 5.2]{Pa_SyTr_2001}, $\mathrm{PSL}_n(D)$ is finite. Recall that there is the classical theorem of Schur which says that for any group $G$ if the central factor group $G/Z(G)$ is finite then the derived subgroup $G'$ is also finite~\cite{Pa_Schur_1904}. Hence, the derived subgroup of $\mathrm{SL}_n(D)$ is finite. Since $\mathrm{SL}_n'(D)=\mathrm{SL}_n(D)$, it follows that $\mathrm{SL}_n(D)$ is finite, a contradiction. Therefore, we can suppose that $D$ is not a locally finite field. Then, by~\cite[4.5.1]{Pa_ShWe_86}, $\mathrm{SL}_n(D)$ contains a non-cyclic free subgroup, say $N.$ Now, we have 
	\begin{eqnarray*}
		\mathrm{PSL}_n(D)&=&\mathrm{SL}_n(D)/Z(\mathrm{SL}_n(D))\\
		&\supseteq& Z(\mathrm{SL}_n(D))N/Z(\mathrm{SL}_n(D))\\
		&\cong& N/N\cap Z(\mathrm{SL}_n(D)).
	\end{eqnarray*}
	Since $N$ is a non-cyclic free group, $Z(N)=1$, and so $N\cap Z(\mathrm{SL}_n(D))=1$. This fact allows us to conclude that $\mathrm{PSL}_n(D)$ contains a non-cyclic free subgroup, namely, some such a subgroup which is isomorphic to $N$. By~\cite[Theorem 2.5]{Pa_HaiChua_2025}, $\mathrm{PSL}_n(D)$ has infinite co-central rank, a contradiction. Thus, the conclusion holds for $\mathrm{PSL}_n(D)$. 
	
	Finally, it remains the case of $\mathrm{PGL}_n(D)$ to consider. Observe that $$\mathrm{PGL}_n'(D)\cong \mathrm{PSL}_n(D).$$ Since the conclusion holds for its derived subgroup $\mathrm{PGL}_n'(D)$, it holds also for the group $\mathrm{PGL}_n(D)$ as well. The proof of the theorem is now complete.
\end{proof}
\begin{theorem}\label{th:4.6} Let $D$ be an infinite division ring, and $n\geq 2$ an integer. Then, the following statements hold:
	\begin{itemize}
		\item [(1)] If an almost subnormal subgroup $G$ of the general skew linear group $\mathrm{GL}_n(D)$ has finite co-central rank, then  $G\subseteq Z(\mathrm{GL}_n(D))$.
		\item [(2)] If an almost subnormal subgroup $H$ of the special skew linear group $\mathrm{SL}_n(D)$  has finite co-central rank, then  $H\subseteq Z(\mathrm{SL}_n(D))$.
		\item [(3)] The projective general skew linear group $\mathrm{PGL}_n(D)$ contains no non-trivial almost subnormal subgroups of finite co-central rank.
		\item [(4)] The projective special skew linear group $\mathrm{PSL}_n(D)$ contains no non-trivial almost subnormal subgroups of finite co-central rank.
	\end{itemize}
\end{theorem}
\begin{proof} (1) Suppose that $G$ is an almost subnormal subgroup of finite co-central rank of the general skew linear group $\mathrm{GL}_n(D).$ If $G$ is not contained in $Z(\mathrm{GL}_n(D))$, then by~\cite[Theorem 3.3]{Pa_nbh_17}, $G$ contains $\mathrm{SL}_n(D)$. Being a subgroup of a group of finite co-central rank, $\mathrm{SL}_n(D)$ has finite co-central rank. By Lemma~\ref{lem:4.5}, $D$ is finite, a contradiction. Hence, we conclude that $G\subseteq Z(\mathrm{GL}_n(D)).$ 
	
(2) Suppose that $H$ is an almost subnormal subgroup of finite co-central rank of the special skew linear group $\mathrm{SL}_n(D).$ Then, $H$ is also almost subnormal in  $\mathrm{GL}_n(D)$ because $\mathrm{SL}_n(D)$ is normal in $\mathrm{GL}_n(D)$. By the conclusion of (1), $H\subseteq Z(\mathrm{GL}_n(D))$, which implies that  $H\subseteq Z(\mathrm{GL}_n(D))\cap \mathrm{SL}_n(D)=Z(\mathrm{SL}_n(D)).$ 
	
	(3) Suppose by contrary that $\mathrm{PGL}_n(D)$ contains a non-trivial almost subnormal subgroup $L$ of finite co-central rank. Then, $L=N/Z(\mathrm{GL}_n(D))$ for some almost subnormal subgroup $N$ of the group $\mathrm{GL}_n(D)$, and $N$ properly  contains the center $Z(\mathrm{GL}_n(D)).$ According to~\cite[Theorem 3.3]{Pa_nbh_17},  $N\supseteq\mathrm{SL}_n(D),$ and so it follows that $L$ contains the derived subgroup $\mathrm{PGL}_n'(D)$ of the group $\mathrm{PGL}_n(D).$ Being a subgroup of a group of finite co-central rank, $\mathrm{PGL}_n'(D)$ has finite co-central rank. Now, in view of the isomorphism $\mathrm{PGL}_n'(D)\cong\mathrm{PSL}_n(D),$ we get that $\mathrm{PSL}_n(D)$ has finite co-central rank. By Lemma~\ref{lem:4.5}, $D$ is finite, a contradiction, and the conclusion of (3) follows. 
	
	(4) Suppose by contrary that $\mathrm{PSL}_n(D)$ contains a non-trivial almost subnormal subgroup  of finite co-central rank, say $M$. Then, $M=H/Z(\mathrm{SL}_n(D))$ for some  almost subnormal subgroup $H$ of $\mathrm{SL}_n(D)$, and $H$ properly contains $Z(\mathrm{SL}_n(D)).$ According to~\cite[Theorem 3.3]{Pa_nbh_17}, it follows that $H=\mathrm{SL}_n(D),$ which implies that $M=\mathrm{PSL}_n(D)$.  Therefore, the group $\mathrm{PSL}_n(D)$ has finite co-central rank, and by Lemma~\ref{lem:4.5}, $D$ is finite, a contradiction. The result follows.
\end{proof}

\section{The multiplicative group of a division ring}\label{S5}

In this section, we investigate the structure of multiplicative groups of division rings with finite special rank. Let $D$ be a division ring.  We prove that the multiplicative group $D^*$ of $D$ has finite special rank if and only if $D$ is a locally finite field (see Theorem~\ref{th:5.5}). As a corollary, it is shown that if $D^*$ is a finitely generated group of finite special rank, then $D$ is a finite field (see Corollary~\ref{cor:5.7}). Also, we show  that Conjecture~\ref{conj:1} holds for weakly locally finite division rings (see Theorem~\ref{th:5.10}).

Let $G$ be an abelian group. A subset $X$ of $G,$ consisting of elements of infinite order, is said to be \textit{$\mathrm{Z}$-independent} or simply \textit{independent} if, given distinct elements $x_1,x_2,\ldots, x_n\in X$ and integers $k_1, k_2,\ldots, k_r,$ the relation $x_1^{k_1}x_2^{k_2}\cdots x_r^{k_r}=1$ implies that $x_j^{k_j}=1$ for all $1\leq j\leq r$ (see~\cite[Definition 2.1.1]{Bo_Dixon_2017}). Observe that since $x_j$ is of infinite order, it follows that $k_j=0$.  The cardinality of a maximal $\mathbb{Z}$-independent subset of the group $G$ is called the \textit{$\mathbb{Z}$-rank} or \textit{torsion-free rank} of $G,$ denoted by $r_{\mathbb{Z}}(G)$ (see~\cite[Definition 2.1.5]{Bo_Dixon_2017}). Now, for any group $G,$ recall that $G$ is said to have \textit{finite $0$-rank} $r_0(G)=r$ if $G$ has an ascending series whose factors are infinite cyclic or periodic, and the number of infinite cyclic factors is exactly $r.$ If no such integer $r$ exists, then we say that $G$ has \textit{infinite $0$-rank}. If $G$ has no such ascending series, then we say that the $0$-rank is undefined. Of course, the $0$-rank of a periodic group is $0.$  The $0$-rank has also been called the \textit{torsion-free rank} or \textit{the Hirsch number} of the group $G$ in some papers. It was noted in \cite{Bo_Dixon_2017} that if $G$ is abelian, then the $\mathbb{Z}$-rank and the $0$-rank are equal, and so $r_0(G)=r_{\mathbb{Z}}(G)$ (see~\cite[page 52]{Bo_Dixon_2017}). Also, in this case, we have 
$r_0(G)=r_0(G/\mathrm{Tor}(G))$, where $\mathrm{Tor}(G)$ is the torsion subgroup of $G$ (see \cite[Proposition 2.1.6]{Bo_Dixon_2017}).
These facts together with the results in \cite[Lemmas 6.1.11 and 6.1.13]{Bo_Dixon_2017} allow us to get the following result on the relations between the $0$-rank and the special rank of abelian groups.  
\begin{lemma}\label{lem:5.1} For an abelian group $G$, the following assertions hold:
	\begin{itemize}
		\item [(1)] $r_0(G)=r_0(G/\mathrm{Tor}(G)).$
		\item [(2)] $r(G)=r(\mathrm{Tor}(G))+r(G/\mathrm{Tor}(G)).$
		\item [(3)] If $G$ has finite special rank, then $G$ has finite $0$-rank and $$r(G)=r(\mathrm{Tor}(G))+r_0(G),$$ where $r_0(G)=r_0(G/\mathrm{Tor}(G))=r(G/\mathrm{Tor}(G)).$
		\item [(4)] If $G$ is torsion-free of finite special rank, then $r(G)=r_0(G).$
	\end{itemize}	
\end{lemma} 
\begin{lemma}\label{lem:5.2} Let $\mathbb{Q}$ be the field of rational numbers. Then, $$r_0(\mathbb{Q}^*)=r_0(\mathbb{Q}^*/\mathrm{Tor}(\mathbb{Q}^*))=r_0(\mathbb{Q}^{**}).$$ Moreover, the following assertions hold:
	\begin{itemize}
		\item [(1)] The $0$-rank of $\mathbb{Q}^*$ is infinite.
		\item [(2)] The special rank of $\mathbb{Q}^*$ is infinite.
		\item [(3)] The special rank of $\mathbb{R}^*$ is infinite.
		\item [(4)] The special rank of $\mathbb{C}^{*}$ is infinite.
		\item [(5)] The special rank of $\mathbb{H}^*$ is infinite.
	\end{itemize}
\end{lemma}
\begin{proof} Let $\mathbb{Q}^{**}$ be the multiplicative group of positive rational numbers. Then, $\mathbb{Q}^{**}$ is a torsion-free abelian subgroup of the multiplicative group $\mathbb{Q}^*$ and the quotient group $\mathbb{Q}^*/\mathrm{Tor}(\mathbb{Q}^*)\cong \mathbb{Q}^{**}$ with $\mathrm{Tor}(\mathbb{Q}^*)=\{1,-1\}.$ Hence, according to Lemma~\ref{lem:5.1}, $$r_0(\mathbb{Q}^*)=r_0(\mathbb{Q}^*/\mathrm{Tor}(\mathbb{Q}^*))=r_0(\mathbb{Q}^{**}).$$ We see that the set of primes is a maximal independent subset in $\mathbb{Q}^{**},$ and so the $0$-rank $r_0(\mathbb{Q}^{**})$ is infinite. Hence, we conclude that $\mathbb{Q}^*$ has infinite $0$-rank. By Lemma~\ref{lem:5.1}, it follows that $\mathbb{Q}^*$ has infinite special rank, too. Since every subgroup of a group of finite special rank is of finite special rank (see e.g. \cite[Lemma~ 1]{Pa_ChBiHa_22}), it follows that the multiplicative groups $\mathbb{R}^*, \mathbb{C}^*$ and $\mathbb{H}^*$ have infinite special rank.
\end{proof}
\begin{lemma}\label{lem:5.3} Let $D$ be an algebraic division algebra over a field $F.$ If $F$ is finite, then $D$ is a locally finite field, and the special rank $r(D^*)=1.$
\end{lemma}
\begin{proof} Suppose that $F$ is finite. Then, by a theorem of N. Jacobson~\cite[Theorem~ 8]{Pa_Jacobson_1945}, $D$ is a field. Let $S=\{a_1,a_2,\ldots, a_k\}$ be any finite subset of the field $D$. Then, the subfield $F(S)=F(a_1,a_2,\ldots, a_k)$ generated by the algebraic elements $a_1,a_2,\ldots, a_k$ over $F$ must be a finite-dimensional extension field of $F.$ Since $F$ is finite, it follows that $F(S)$ is finite, too. Hence, $D$ is a locally finite field. Now, we show that the special rank of $D^*$ is $1$. Let $H=\langle a_1, a_2, \dots, a_n\rangle$ be an arbitrary finitely generated subgroup of $D^*$. Then, the subfield $K$ of $D$ generated by elements $a_1, a_2, \dots, a_n$ is finite, which implies that the multiplicative group $K^*$ is cyclic, and so $H$ is cyclic, too. Hence, the multiplicative group $D^*$ is locally cyclic, and so $r(D^*)=1.$ 
\end{proof}
\begin{lemma}\label{lem:5.4} For a division ring $D$, the following assertions hold:
	\begin{itemize}
		\item [(1)] If $D$ has characteristic zero, then $D^*$ has infinite special rank.
		\item [(2)] If $D$ has positive characteristic, then $D^*$ has finite special rank if and only if $D$ is a locally finite field. In this case, $r(D^*)=1.$
	\end{itemize}
\end{lemma}
\begin{proof} (1) If $D$ has characteristic zero, then $D$ contains the field $\mathbb{Q}$ of rational numbers.  By Lemma~\ref{lem:5.2}, the group $\mathbb{Q}^*$ has infinite special rank, and according to~\cite[Lemma~ 1]{Pa_ChBiHa_22}, $D^*$ also has infinite special rank. Hence, the result follows. 
	
(2) Assume that $D$ has positive characteristic $p.$ Suppose that $D^*$ has finite special rank. Let $\mathbb{F}_p$ be the prime subfield of $D$. We claim that $D$ is algebraic over $\mathbb{F}_p$. Suppose by contrary that $D$ contains an element $\alpha$, which is trancendental over $\mathbb{F}_p.$ Consider the subgroup $G=(\mathbb{F}_p(\alpha))^*$ of $D^*.$ According to Lemma~\ref{lem:5.1}, we have $$r_0(G)=r_0(G/\mathrm{Tor}(G))=r(G/\mathrm{Tor}(G)).$$ 
Since $\alpha$ is trancendental over $\mathbb{F}_p$, it is clear the subset $\{\alpha^i\mid i\in\mathbb{Z}\}$ is maximal independent in $G,$ and so the $0$-rank $r_0(G)$ is infinite. On the other hand, by the supposition, the special rank of $D^*$ is finite, which implies that its co-central rank is finite, too. Hence, the group $G$, being a subgroup of $D^*$, also has finite co-central rank. This contradiction allows us to conclude that $D$ is algebraic over the finite field $\mathbb{F}_p.$ Thus, in view of Lemma~\ref{lem:5.3}, $D$ is a locally finite field. Conversely, if $D$ is a locally finite field, then again by Lemma~\ref{lem:5.3}, the special rank $r(D^*)=1.$ The proof of the theorem is complete. 
\end{proof}
\begin{theorem}\label{th:5.5} The multiplicative group $D^*$ of a division ring $D$  has finite special rank if and only if $D$ is a locally finite field. In this case, $r(D^*)=1$.
\end{theorem}
\begin{proof} Assume that $D^*$ has finite special rank. If $D$ has characteristic zero, then by Lemma~\ref{lem:5.4}, $D^*$ has infinite special rank, a contradiction. Hence, we can conclude that $D$ has positive characteristic. Again by Lemma~\ref{lem:5.4}, $D$ is a locally finite field and the special rank $r(D^*)=1.$ Conversely, if $D$ is a locally finite field, then the special rank $r(D^*)=1$ by Lemma~\ref{lem:5.3}. The proof of the theorem is complete.
\end{proof}
\begin{corollary}\label{cor:5.6} Let $D$ be a division ring with center $F$. Then, the following conditions are equivalent:
	\begin{itemize}
		\item [(1)] The special rank of $D^*$ is $1$.
		\item [(2)] $D$ is a locally finite field.
		\item [(3)] $D^*$ is locally finite.
		\item [(4)] $D^*$ is periodic.
		\item [(5)] $D^*$ is locally cyclic.
		\item [(6)] $D^*$ has finite special rank.
	\end{itemize}		
\end{corollary}
\begin{proof}  In view of Theorem \ref{th:5.5}, we have the equivalence $(1) \Leftrightarrow (2)$. The implications (2) $\Rightarrow$ (3) $\Rightarrow$ (4) are obvious. Assume that $(4)$ holds. Because the group $\mathbb{Q}^*$ is not periodic, $D$ must have the prime characteristic, say $\mathrm{char}(D)=p>0$. Then, $D$ is a division ring, algebraic over its prime subfield $\mathbb{F}_p$. Hence, by the well-known theorem of Jacobson (see, e.g. \cite[(13.11) Theorem]{Bo_Lam_1991}), $D$ is a field. In this case, it is clear that $D^*$ is locally cyclic, and so the condition (5) holds. Finally, the implication $(5)\Rightarrow (6)$ is obvious, and $(6)\Rightarrow (1)$ follows from Theorem \ref{th:5.5}, and the proof of the corollary is complete. 
\end{proof}	
Let $D$ be a division ring. In \cite[Conjecture 1]{Pa_Akbari_1999}, the authors conjectured that if the multiplicative group $D^*$ is finitely generated then $D$ is a field. In \cite[Theorem~1]{Pa_Akbari_1999}, it was shown that this conjecture holds in case $D$ is centrally finite. However, the conjecture remains open in general. Theorem~\ref{th:5.5} gives us the following useful corollary, answering particularly to this conjecture.
\begin{corollary}\label{cor:5.7} Let $D$ be a division ring. If the multiplicative group $D^*$ is finitely generated of finite special rank, then $D$ is a finite field.
\end{corollary}

Recall that a group $G$ is said to be a \textit{Chernikov group} if $G$ contains a normal subgroup $N$ of finite index which is a direct product of finitely many Prufer $p$-groups $C_{p^{\infty}}$. Such groups were named in honour of S. N. Chernikov, who made an extensive study of groups with the minimum condition. Chernikov groups satisfy the minimal condition. It is known that Prufer $p$-groups $C_{p^{\infty}}$ has the minimum condition on subgroups (see~\cite[ Lemma 1.3.3.]{Bo_Dixon_2017}). Further, such groups are locally cyclic, and so they have special rank $1.$ This implies that Chernikov groups have finite special rank (see also~\cite[Example (6)]{Pa_Dixon_2008}. From Theorem~\ref{th:5.5}, we get the following corollary.
\begin{corollary}\label{cor:5.8} Let $D$ be a division ring. If the multiplicative group $D^*$ is a Chernikov group, then $D$ is a locally finite field and the special rank $r(D^*)=1.$
\end{corollary}
\begin{corollary}\label{cor:5.9} Let $D$ be a division ring, and $n$ a positive integer. Then, the general linear group $\mathrm{GL}_n(D)$ has finite special rank if and only if either $D$ is a locally finite field in case $n=1$ or $D$ is finite field in case $n\geq 2.$
\end{corollary}
\begin{proof} The result follows from Theorem~\ref{th:5.5} and Lemma~\ref{lem:4.5}.
\end{proof}
The Part (1) of the following theorem gives the positive answer to Conjecture~\ref{conj:1} for weakly locally finite division rings.
\begin{theorem}\label{th:5.10} Let $D$ be a weakly locally finite division ring with  center $F$. Then, the following assertions hold:
	\begin{itemize}
		\item [(1)] If an almost subnormal subgroup $G$ of the multiplicative group $D^*$  has finite co-central rank, then  $G$ is central. In particular, if the group $D^*$ has finite co-central rank then $D$ is a field.
		\item [(2)] If an almost subnormal subgroup $H$ of the derived subgroup $D'$ of $D^*$  has finite co-central rank then  $H$ is contained in the center $Z(D')$ of $D'$.
		\item [(3)] If $D$ is non-commutative, then the central factor group $D^*/F^*$ contains no non-trivial almost subnormal subgroups of finite co-central rank. Consequently, the group $D^*/F^*$ has infinite co-central rank.
		\item [(4)] If $D$ is non-commutative, then the central factor group $D'/Z(D')$ contains no non-trivial almost subnormal subgroups of finite co-central rank. Consequently, the group $D'/Z(D')$ has infinite co-central rank.
	\end{itemize}
\end{theorem}
\begin{proof} (1) Assume that $G$ is an almost subnormal subgroup of $D^*.$ Then, according to~\cite[Theorem 4.2]{Pa_nbh_17} either $G\subseteq F$ or $G$ contains a non-cyclic free subgroup. Suppose that $G$ has finite co-central rank. If $G$ contains a non-cyclic free subgroup, then by \cite[Theorem 2.5]{Pa_HaiChua_2025}, $G$ has infinite co-central rank, a contradiction. Hence, $G\subseteq F.$  
	
(2) Assume that $H$ is an almost subnormal subgroup of the derived subgroup $D'.$ Then, $H$ is also an almost subnormal subgroup of the multiplicative group $D^*.$ If $H$ has finite co-central rank, then $H\subseteq F$ by the conclusion of (1). This implies that $H\subseteq F^*\cap D'=Z(D').$  
	
(3) Suppose by contrary that the central factor group $D^*/F^*$ contains a non-trivial almost subnormal subgroup $L$ of finite co-central rank. Then, there exists a non-central almost subnormal subgroup $N$ of the group  $D^*$ containing $F^*$ such that $L=N/F^*.$ According to~\cite[Theorem 4.2]{Pa_nbh_17}, $N$ contains a non-cyclic free subgroup, say $P.$ We have 
	$$P/(F^*\cap P)\cong PF^*/F^*\subseteq N/F^*=L.$$ 
	Observe that $F^*\cap P\subseteq Z(P).$ Since $P$ is a non-cyclic free group, $Z(P)=1,$ which implies that $F^*\cap P=1$, and so $P\cong PF^*/F^*.$ Thus, $L$ contains a non-cyclic free subgroup $PF^*/F^*.$ Therefore, according to~\cite[Theorem 2.5]{Pa_HaiChua_2025}, the subgroup $L$ has infinite co-central rank, a contradiction, and the result follows.
	
	(4) Suppose by contrary that the central factor group $D'/Z(D')$ contains a  non-trivial almost subnormal subgroup of finite co-central rank. Since $$(D^*/F^*)'\cong D'/Z(D'),$$ it follows that $(D^*/F^*)'$ contains non-trivial an almost subnormal subgroup of finite co-central rank. Now, one has $(D^*/F^*)'$ is normal in $D^*/F^*,$ and so the central factor group $D^*/F^*$ contains a non-trivial almost subnormal subgroup of finite co-central rank. This contradicts to the conclusion of (3), and the result follows.
\end{proof}
\begin{corollary}\label{cor:5.11} Let $D$ be an infinite weakly locally finite division ring with center $F$, and $n$ a positive integer. Then, the following assertions hold:
	\begin{itemize}
		\item [(1)] If $G$ is an almost subnormal subgroup of the general skew linear group $\mathrm{GL}_n(D),$ then $G$ has finite co-central rank if and only if $G\subseteq Z(\mathrm{GL}_n(D))$.
		\item [(2)] If $H$ is an almost subnormal subgroup of the special skew linear group $\mathrm{SL}_n(D),$ then $H$ has finite co-central rank if and only if $H\subseteq Z(\mathrm{SL}_n(D))$.
		\item [(3)] If $D$ is noncommutative, then the group $\mathrm{PGL}_n(D)$ contains no non-trivial almost subnormal subgroups of finite co-central rank.
		\item [(4)] If $D$ is noncommutative, then the group $\mathrm{PSL}_n(D)$ contains no non-trivial almost subnormal subgroups of finite co-central rank.
	\end{itemize}
\end{corollary}
\begin{proof} The result follows from Theorems~\ref{th:4.6} and~\ref{th:5.10}.
\end{proof}
\section{Linear groups over left semisimple rings }\label{S6}

In this section, we investigate the structure of linear groups over left semisimple rings with finite co-central rank. Let $R$ be a left semisimple ring,  $n$ a positive integer, and $G$ a subgroup of the general linear group $\mathrm{GL}_n(R).$ We show that if $G$ is locally generalized radical of finite co-central rank, then $G$ is solvable-by-finite. Also, it is proved that $G$ is locally generalized radical of finite special rank if and only if $G$ is (poly-(locally cyclic))-by-finite (see Theorem~\ref{th:6.7}). Let $R^\times$ stands for the unit group of $R$. We prove that if $R^\times$ has finite special rank then there exist positive integers $n_1, n_2,\ldots, n_k$ and locally finite fields $F_1, F_2,\ldots, F_k$ such that $R\cong\prod_{i=1}^{k}\mathrm{M}_{n_i}(F_i)$, and $R^\times$ is abelian-by-finite. Also, it is shown that $R^\times$ is finitely generated of finite special rank if and only if it is polycyclic-by-finite.

For the case $n\geq 2,$ we prove that the general linear group $\mathrm{GL}_n(R)$ has finite co-central rank if and only if $\mathrm{GL}_n(R)$ is finite. In this case, $$\mathrm{M}_n(R)\cong \mathrm{M}_{n_1}(F_1)\times \mathrm{M}_{n_2}(F_2)\times\cdots\times \mathrm{M}_{n_r}(F_r),$$ where each $F_i$ is a finite field and $n_i\geq 2$ (see Theorem~\ref{th:6.3}).

For our further use, we need the following lemma, which follows immediately from the Wedderburn-Artin (see, e.g. \cite[(3.5) Theorem]{Bo_Lam_1991}).
\begin{lemma}\label{lem:6.1} Let $R$ be a left semisimple ring. Then, there exist positive integers $m_1, m_2,\ldots, m_r$ and division rings $D_1, D_2,\ldots, D_r$ such that $R\cong\prod_{i=1}^{r}\mathrm{M}_{m_i}(D_i).$ If $n$ is a positive integer, then  $\mathrm{M}_n(R)\cong \prod_{i=1}^{r}\mathrm{M}_{n_i}(D_i)$ with $n_i=nm_i.$ Moreover, the following assertions hold:
	\begin{itemize}
		\item [(1)] $\mathrm{GL}_n(R)\cong\prod_{i=1}^{r}\mathrm{GL}_{n_i}(D_i).$
		\item [(2)] $Z(\mathrm{GL}_n(R))\cong\prod_{i=1}^{r}Z(D_i^*).$
		\item [(3)] $[\mathrm{GL}_n(R),\mathrm{GL}_n(R)]\cong\prod_{i=1}^{r}\mathrm{GL}_{n_i}'(D_i).$
		\item [(4)] $\mathrm{GL}_n(R)/Z(\mathrm{GL}_n(R))\cong\prod_{i=1}^{r}\mathrm{PGL}_{n_i}(D_i).$
	\end{itemize}
\end{lemma}
\begin{lemma}\label{lem:6.2} Let $G, G_1,\ldots, G_s$ be groups, and $G=\prod_{i=1}^s G_i$. Then, the following statements hold:
	\begin{itemize}
		\item [(1)] $G$ has finite special rank if and only if all $G_i$ have finite special rank. In this case, $$r(G)\leq\sum_{i=1}^{s}r(G_i).$$
		\item [(2)] If $G$ has finite co-central rank, then all $G_i$ have finite co-central rank, and  $r_c(G_i)\leq r_c(G).$
	\end{itemize}	
\end{lemma}
\begin{proof} Clearly, it suffices to prove the lemma for the case $s=2.$ Thus, assume that $G=G_1\times G_2$. Then, $G_1\cong G/G_2$ and $G_2\cong G/G_1$. 
	
	(1) If $r(G)$ is finite, then by~\cite[Lemma 1]{Pa_ChBiHa_22}, both $r(G_1)$ and $r(G_2)$ are finite. Conversely, if $r(G_1)$ and $r(G_2)$ are finite, then so is $r(G/G_1)=r(G_2).$ Thus, according to~\cite[Lemma 1]{Pa_ChBiHa_22}, $r(G)$ is finite, and $r(G)\leq r(G_1)+r(G/G_1)=r(G_1)+r(G_2).$
	
	(2) If $r_c(G)$ is finite, then, by~\cite[Lemma 3.1]{Pa_ChNaHa_24}, both $r_c(G/G_1)$ and $r_c(G/G_2)$ are finite, and that $r_c(G_2)=r_c(G/G_1)\leq r_c(G), r_c(G_1)=r_c(G/G_2)\leq r_c(G).$ This implies that $G_1$ and $G_2$ have finite co-central rank. 
\end{proof}
\begin{theorem}\label{th:6.3} Let $R$ be a left semisimple ring, and $n$ a positive integer. Then, the following statements hold:
	\begin{itemize}
		\item [(1)] If the unit group $R^\times$ has finite special rank, then $R^\times$ is abelian-by-finite. Moreover, $R\cong R_1\times R_2\times\cdots\times R_r,$ where for each $i$,  either $R_i$ is a locally finite field, or $R_i\cong \mathrm{M}_{n_i}(F_i)$ with $F_i$ is a finite field and $n_i\geq 2.$ Consequently, the unit group $R^\times$ is finitely generated of finite special rank if and only if it is polycyclic-by-finite.	
		\item [(2)] If $n\geq 2,$ then the general linear group $\mathrm{GL}_n(R)$ has finite co-central rank if and only if $\mathrm{GL}_n(R)$ is finite. Moreover, $$\mathrm{M}_n(R)\cong \mathrm{M}_{n_1}(F_1)\times \mathrm{M}_{n_2}(F_2)\times\cdots\times \mathrm{M}_{n_r}(F_r),$$ where for each $i$, $F_i$ is a finite field and $n_i\geq 2.$	
	\end{itemize}	
\end{theorem}
\begin{proof} By Lemma~\ref{lem:6.1}, there exist positive integers $m_1, m_2,\ldots, m_r$ and division rings $D_1, D_2,\ldots, D_r$ such that the matrix ring $\mathrm{M}_n(R)\cong\prod_{i=1}^{r}\mathrm{M}_{n_i}(D_i),$ and the general linear group $\mathrm{GL}_n(R)\cong\prod_{i=1}^{r}\mathrm{GL}_{n_i}(D_i)$ with $n_i=nm_i.$
	
	(1) If $R^\times$ has finite special rank, then for all $i$, the general skew linear group $\mathrm{GL}_{n_i}(D_i)$ has finite special rank by Lemma~\ref{lem:6.2}. According to Corollary~\ref{cor:4.3}, $D_i$ a locally finite field in case $n_i=1$ and $D_i$ is a finite field in case $n_i\geq 2.$ Hence, we conclude that all $\mathrm{GL}_{n_i}(D_i)$ are abelian-by-finite. Being a finite direct product of abelian-by-finite groups, it follows that the unit group $R^\times$ is abelian-by-finite. If $R^\times$ is finitely generated, then clearly that $R^\times$ is polycyclic-by-finite. The converse is obvious.
	
	(2) Assume that $n\geq 2.$ If the general linear group $\mathrm{GL}_n(R)$ has finite co-central rank, then for all $i$, the general skew linear group $\mathrm{GL}_{n_i}(D_i)$ has finite co-central rank by Lemma~\ref{lem:6.2}. Thus, in view of Lemma~\ref{lem:4.5}, $D_i$ is a finite field, and so $\mathrm{GL}_{n_i}(D_i)$ is finite for all $i.$ This implies that the group $\mathrm{GL}_n(R)$ is finite. 
\end{proof}
\begin{theorem}\label{th:6.4} Let $R$ be a left semisimple ring, $n$ a positive integer. Assume that $G$ is a subgroup of finite co-central rank of the general linear group $\mathrm{GL}_n(R)$. Then, the following assertions hold:
	\begin{itemize}
		\item [(1)] If $G$ is locally nilpotent, then $G$ is metanilpotent.
		\item [(2)] If $G$ is locally solvable, then $G$ is solvable.
		\item [(3)] If $G$ is locally (residually finite), then $G$ is solvable-by-finite.
		\item [(4)] If $G$ is locally finite, then $G$ is solvable-by-finite.
	\end{itemize}	
\end{theorem}
\begin{proof} By Lemma~\ref{lem:6.1}, there exist positive integers $m_1, m_2,\ldots, m_r$ and division rings $D_1, D_2,\ldots, D_r$ such that  $\mathrm{M}_n(R)\cong\prod_{i=1}^{r}\mathrm{M}_{n_i}(D_i),$ and  $$\mathrm{GL}_n(R)\cong\prod_{i=1}^{r}\mathrm{GL}_{n_i}(D_i), \text{ where } n_i=nm_i.$$ 
	Identifying the group $\mathrm{GL}_n(R)$ with the direct product  $\prod_{i=1}^{r}\mathrm{GL}_{n_i}(D_i)$, we then can write $$\mathrm{GL}_n(R)=\prod_{i=1}^{r}\mathrm{GL}_{n_i}(D_i).$$ 
	Consider the projections $\pi_i: \mathrm{GL}_n(R)\longrightarrow \mathrm{GL}_{n_i}(D_i)$
	for all $i\in\{1,2,\ldots, r\}.$ Being the homomorphic image of a group of finite co-central rank, the group $\pi_i(G)$ also has finite co-central rank. Observe that $G$ is a subgroup of the group $P=\prod_{i=1}^{r}\pi_i(G).$
	
	(1) If $G$ is locally nilpotent, then $\pi_i(G)$ is a locally nilpotent subgroup of the skew general linear group $\mathrm{GL}_{n_i}(D_i).$ Then, according to~\cite[Theorem 3.12]{Pa_ChNaHa_24}, all $\pi_i(G)$ are metanilpotent, and so $P$ is metanilpotent, too. Being a subgroup of a metanilpotent group, it follows that $G$ is metanilpotent, and the result follows.
	
	(2) If $G$ is locally solvable, then $\pi_i(G)$ is locally solvable in the group $\mathrm{GL}_{n_i}(D_i).$ By Proposition~\ref{pro:3.1}, all $\pi_i(G)$ are solvable, and therefore $P$ is solvable, too. Being a subgroup of a solvable group, it follows that $G$ is solvable.
	
	(3) Assume that $G$ is a locally (residually finite) group. Then, according to Theorem~\ref{th:3.4}, $G$ is (locally solvable)-by-finite, and so the group $G$ contains a locally solvable normal subgroup $N$ of finite co-central rank such that the quotient group $G/N$ is finite. By the conclusion of (2), $N$ is solvable, and consequently,  $G$ is solvable-by-finite.
	
	(4) Assume that $G$ is locally finite. We recall that finite groups are residually finite. Thus, $G$ is locally (residually finite). By (3), $G$ is solvable-by-finite. 
\end{proof}
A. Tresch~\cite[Lemma 15]{Pa_Tr_2004} shows that every residually solvable group of finite co-central rank is solvable. From the fact, and together with Theorem~\ref{th:6.4} and Theorem~\ref{th:2.5}, we get the following result.
\begin{corollary}\label{cor:6.5} Let $R$ be a left semisimple ring, $n$ a positive integer. Assume that $G$ is a subgroup of finite co-central rank in the general linear group $\mathrm{GL}_n(R)$. Then, the following assertions are equivalent:
	\begin{itemize}
		\item [(1)] $G$ is residually solvable.
		\item [(2)] $G$ is solvable.
		\item [(3)] $G$ is locally solvable.
		\item [(4)] $G$ is hyperabelian.
		\item [(5)] $G$ is radical.
		\item [(6)] $G$ is locally radical.
	\end{itemize}
\end{corollary}
\begin{corollary}\label{cor:6.6}  Let $R$ be a left semisimple ring, and $n$ a positive integer. Assume that $G$ is a subgroup of the general linear group $\mathrm{GL}_n(R).$ If $G$ is a locally (residually finite) group of finite special rank, then $G$ is (poly-(locally cyclic))-by-finite.
\end{corollary}
\begin{proof} The result follows from Theorem~\ref{th:6.4} and Theorem~\ref{th:3.5}.
\end{proof}
\begin{theorem}\label{th:6.7} Let $R$ be a left semisimple ring, $n$ a positive integer, and $G$ a subgroup of the general linear group $\mathrm{GL}_n(R).$ Then, the following statements hold:
	\begin{itemize}
		\item [(1)] If $G$ is locally generalized radical of finite co-central rank, then $G$ contains a solvable normal subgroup $H$ of finite co-central rank such that the quotient group $G/H$ is finite. In particular, $G$ is solvable-by-finite.
		\item [(2)] If $G$ is Noetherian and $G$ contains a solvable normal subgroup $N$ of finite co-central rank such that $G/N$ is finite, then $G$ is polycyclic-by-finite. 
		\item [(3)] $G$ is locally generalized radical of finite special rank if and only if $G$ contains a solvable normal subgroup $H$ of finite special rank such that $G/H$ is finite. 
		\item [(4)] $G$ is locally generalized radical of finite special rank if and only if $G$ is (poly-(locally cyclic))-by-finite.
	\end{itemize}
\end{theorem}
\begin{proof} (1) Suppose that $G$ is locally generalized radical of finite co-central rank. In view of Theorem~\ref{th:3.3}, $G$ is (locally solvable)-by-finite. Then, $G$ contains a locally solvable normal subgroup, say $H$  such that the quotient group $G/H$ is finite. Being a subgroup of a group of finite co-central rank, $H$ is itself a group of finite co-central rank, and according to Theorem~\ref{th:6.4}, $H$ is solvable, as desired.
	
	(2) Suppose that $G$ is Noetherian and $G$ contains a solvable normal subgroup $N$ of finite co-central rank such that $G/N$ is finite. Being a subgroup of a Noetherian group, $N$ is itself a Noetherian group. Therefore, $N$ is a Noetherian solvable group, and by~\cite[Lemma 2]{Zassenhaus_1969}, $N$ is polycyclic, which implies that $N$ has finite special rank. Thus, in view of~\cite[Lemma 1]{Pa_ChBiHa_22}, $G$ has finite special rank, and, consequently, the co-central rank of $G$ is finite. Since $N$ is polycyclic and $G/N$ is finite, $G$ is polycyclic-by-finite. 
	
	(3) Assume that $G$ is locally generalized radical of finite special rank. Then, by conclusion of (1), $G$ contains a solvable normal subgroup $H$ such that $G/H$ is finite. Being a subgroup of a group of finite special rank, $H$ has finite special rank. The converse follows from~\cite[Lemma 1]{Pa_ChBiHa_22}.
	
	(4) Assume that $G$ is locally generalized radical of finite special rank. Then, by conclusion of (3), $G$ is solvable-by-finite. By Theorem~\ref{th:3.5}, $G$ is (poly-(locally cyclic))-by-finite. Conversely, assume that $G$ is (poly-(locally cyclic))-by-finite. Again by Theorem~\ref{th:3.5}, $G$ is solvable-by-finite of finite special rank. Thus, we conclude that $G$ is locally generalized radical of finite special rank.
\end{proof}
Combining Theorem~\ref{th:6.7} and Corollary~\ref{cor:6.5}, we get the following corollary.
\begin{corollary}\label{cor:6.8} Let $R$ be a left semisimple ring, and $n$ a positive integer. Assume that $G$ is a subgroup of finite co-central rank in the general linear group $\mathrm{GL}_n(R).$ Then, the following conditions are equivalent:
	\begin{itemize}
		\item [(1)] $G$ is solvable-by-finite.
		\item [(2)] $G$ is hyperabelian-by-finite.
		\item [(3)] $G$ is (locally solvable)-by-finite.
		\item [(4)] $G$ is (residually solvable)-by-finite.
		\item [(5)] $G$ is (locally solvable)-by-(locally finite).
		\item [(6)] $G$ is radical-by-finite.
		\item [(7)] $G$ is (locally radical)-by-finite.
		\item [(8)] $G$ is locally (solvable-by-finite).
		\item [(9)] $G$ is locally nearly radical.
		\item [(10)] $G$ is nearly radical.
		\item [(11)] $G$ is generalized radical.
		\item [(12)] $G$ is locally generalized radical.
	\end{itemize}
\end{corollary}
\section{Linear groups over semiprimary rings}\label{S7}
In this section, we investigate the structure of linear groups over semiprimary rings with finite co-central rank. Let $R$ be a semiprimary ring, $n$ a positive integer, and $G$ a subgroup of the general linear group $\mathrm{GL}_n(R).$ We show that if $G$ is locally nilpotent of finite co-central rank, then $G$ is a $3$-step polynilpotent group (see Theorem~\ref{th:7.8}). Also, if $G$ is locally solvable of finite co-central rank, then $G$ is solvable (see Theorem~\ref{th:7.9}). Besides, we show that if $G$ is locally generalized radical of finite co-central rank, then $G$ contains a solvable normal subgroup $N$ of finite co-central rank such that the quotient group $G/N$ is finite. As a consequence, it is proved that $G$ is locally generalized radical of finite special rank if and only if $G$ is (poly-(locally cyclic))-by-finite (see Theorem~\ref{th:7.11}).

Let $R$ be a ring, and  $J=J(R)$ be the Jacobson radical of $R$. For a positive integer $k,$ define $$G_0(J)=R^\times,\  G(J)=1+J,\ G_k(J)=1+J^k.$$ It is easy to see that $G_k(J)$ is a normal subgroup of $R^\times$ and $G_i(J)\supseteq G_{i+1}(J).$ Thus, the unit group $R^\times$ has a descending series of normal subgroups:
$$R^\times=G_0(J)\supseteq G_1(J)\supseteq G_2(J)\supseteq\dots\supseteq G_k(J)\supseteq\cdots $$
\begin{lemma}\label{lem:7.1} The following assertions hold for any ring $R$:
	\begin{itemize}
		\item [(1)] $G(J)\triangleleft R^\times$ and $R^\times/G(J)\cong (R/J)^\times.$
		\item [(2)] $G_i(J)\triangleleft R^\times$ and $G_i(J)\supseteq G_{j}(J)$ for all $i\leq j.$
		\item [(3)] $[G_i(J),G_j(J)]\leq G_{i+j}(J)$ for all $i,j\ge 0$.
		\item [(4)] $G_i(J)/G_{i+1}(J)\leq Z(G(J)/G_{i+1}(J)).$
		\item [(5)] The unit group $R^\times$ has a normal descending series:
		$$R^\times=G_0(J)\supseteq G_1(J)\supseteq G_2(J)\supseteq\dots\supseteq G_k(J)\supseteq\cdots$$
		\item [(6)] If $J$ is nipotent ideal of nilpotency class $k,$ then $R^\times$ has a normal series:
		$$R^\times=G_0(J)\supseteq G_1(J)\supseteq G_2(J)\supseteq\dots\supseteq G_k(J)=1$$ such that $G_i(J)/G_{i+1}(J)\leq Z(G(J)/G_{i+1}(J))$ for every $i\in\{1,2,\ldots, k\}.$ Consequently, the subgroup $G(J)$ is a nilpotent group of class at most $k.$
	\end{itemize}	
\end{lemma}
\begin{proof} (1) Observe that $a\in R^\times$ if and only if $a+J\in (R/J)^\times.$ Then, the assignment $a\mapsto a+J$ defines the surjective group hommorphism $\sigma: R^\times\longrightarrow (R/J)^\times$ whose kernel is $G(J).$ Hence, $G(J)$ is normal in $R^\times$, and $R^\times/G(J)\cong (R/J)^\times.$ 
	
	(2) It is obvious that $G_i(J)\triangleleft R^\times.$ Now, for all $i\leq j,$ one has $J^{i}\supseteq J^j,$ and so $$G_i(J)=1+J^i\supseteq 1+J^j=G_{j}(J).$$ 
	
	(3) If $i=j=0$ then there is nothing to prove. If $i=0$ and $j>0$ then the statement is obvious because $G_j(J)$ is normal in the unit group $R^\times$. The case $i>0$ and $j=0$ is similar. Now, assume that $i, j\ge 1$. For any $x=1+a\in G_i(J),$ $y=1+b\in G_j(J),$ where $a\in J^i$ and $b\in J^j,$ we have
	\begin{gather}
		\begin{split}
			[x,y]-1&=x^{-1}y^{-1}xy-1\\
			&=x^{-1}y^{-1}xy-x^{-1}y^{-1}(yx)\\
			&=x^{-1}y^{-1}(xy-yx)\\
			&=x^{-1}y^{-1}(ab-ba)\\
			&\in R(J^iJ^j+J^jJ^i)\subseteq J^{i+j}.
		\end{split}\notag
	\end{gather}
	It follows that $[G_i(J),G_j(J)]\leq G_{i+j}(J).$
	
	(4) In (3), take $j=1$, we have  $$[G_i(J),G(J)]=[G_i(J),G_1(J)]\leq G_{i+1}(J),$$ which implies that $G_i(J)/G_{i+1}(J)\leq Z(G(J)/G_{i+1}(J))$.
	
	(5) The result follows from the result of (2).
	
	(6) Let $k$ be the least integer such that $J^k=0.$ By (5) and (4), we get that $$R^\times=G_0(J)\supseteq G(J)_1\supseteq G_2(J)\cdots\supseteq G_{k-1}(J)\supseteq G_k(J)=1$$ such that $G_i(J)/G_{i+1}(J)\leq Z(G(J)/G_{i+1}(J))$ for every $i\in\{1,2,\ldots, k\}.$ Thus, $G(J)$ is a nilpotent group of class at most $k.$ The lemma is proved.
\end{proof}

If $n$ is a positive integer, and $J(\mathrm{M}_n(R))$ is the Jacobson radical of the matrix ring $\mathrm{M}_n(R)$, then it is known that $J(\mathrm{M}_n(R))=\mathrm{M}_n(J)$, and $$\mathrm{M}_n(R)/J(\mathrm{M}_n(R))=\mathrm{M}_n(R)/\mathrm{M}_n(J)\cong\mathrm{M}_n(R/J).$$ 
If $J$ is nilpotent in $R$, then $\mathrm{M}_n(J)$ is nilpotent in $\mathrm{M}_n(R).$ According to Lemma~\ref{lem:7.1}, $$G(\mathrm{M}_n(J))=1+\mathrm{M}_n(J)=1+J(\mathrm{M}_n(R))$$ is a nilpotent normal subgroup of the general linear group $\mathrm{GL}_n(R)$ and $$\mathrm{GL}_n(R)/G(\mathrm{M}_n(J))\cong (\mathrm{M}_n(R)/\mathrm{M}_n(J))^\times\cong \mathrm{GL}_n(R/J).$$ Now, we set $\mathrm{JL}_n(R):=G(\mathrm{M}_n(J)).$ Then, $\mathrm{JL}_n(R)$ is a normal nilpotent subgroup of the general linear group $\mathrm{GL}_n(R),$ and we have the group isomorphism $$\mathrm{GL}_n(R)/\mathrm{JL}_n(R)\cong \mathrm{GL}_n(R/J).$$ We now summarize the facts above in the following lemma.
\begin{lemma}\label{lem:7.2} Let $R$ be a ring, $J=J(R)$, $n$ a positive integer, and $\mathrm{M}_n(R)$ the matrix ring of degree $n$ over $R$. Then, the following statements hold:
	\begin{itemize}
		\item [(1)] $J(\mathrm{M}_n(R))=\mathrm{M}_n(J)$, and $\mathrm{M}_n(R)/J(\mathrm{M}_n(R))\cong \mathrm{M}_n(R/J).$
		\item [(2)] $\mathrm{JL}_n(R)\triangleleft\mathrm{GL}_n(R)$, and $\mathrm{GL}_n(R)/\mathrm{JL}_n(R)\cong \mathrm{GL}_n(R/J).$
		\item [(3)] If $J$ is a nilpotent ideal of $R,$ then $J(\mathrm{M}_n(R))$ is a nilpotent ideal of  $\mathrm{M}_n(R).$ Moreover, $\mathrm{JL}_n(R)$ is a  nilpotent normal subgroup of the general linear group $\mathrm{GL}_n(R),$ and $\mathrm{GL}_n(R)/\mathrm{JL}_n(R)\cong \mathrm{GL}_n(R/J).$
	\end{itemize}
\end{lemma}
\begin{proposition}\label{pro:7.3} Let $R$ be a ring, and $n$ a positive integer. Assume that the Jacobson radical $J=J(R)$ is  nilpotent, and $R/J$ is finite. Then, the following statements hold:
	\begin{itemize}
		\item [(1)] The group $\mathrm{GL}_n(R)$ is nilpotent-by-finite.
		\item [(2)] If $\mathit{char}(R)=0,$ then $\mathrm{GL}_n(R)$ is (nilpotent torsion-free)-by-finite.
		\item [(3)] If $\mathit{char}(R)=p$ is a prime, then $\mathrm{GL}_n(R)$ is locally finite.
		\item [(4)] If $R/J$ has no zero divisors, then $[R^\times,R^\times]\subseteq \mathit{G}(J).$
	\end{itemize}
\end{proposition}
\begin{proof} Assume that $J$ is a nilpotent ideal of $R$ and $R/J$ is finite.  By Lemma~\ref{lem:7.2}, $\mathrm{JL}_n(R)$ is a  nilpotent normal subgroup of $\mathrm{GL}_n(R),$ and $$\mathrm{GL}_n(R)/\mathrm{JL}_n(R)\cong \mathrm{GL}_n(R/J).$$ 
	
	(1) Since $R/J$ is finite, it follows that $\mathrm{GL}_n(R/J)$ is finite, and so $\mathrm{GL}_n(R)$ is nilpotent-by-finite.
	
	(2)	If $\mathit{char}(R)=0,$ then by~\cite[Lemma 5.3]{Pa_Chua-Hai_2026_Submitted},  $\mathrm{JL}_n(R)$ is a nilpotent torsion-free group, and so $\mathrm{GL}_n(R)$ is a (nilpotent torsion-free)-by-finite group.
	
	(3)	If $\mathit{char}(R)=p,$ then by~\cite[Lemma 5.3]{Pa_Chua-Hai_2026_Submitted}, $\mathrm{JL}_n(R)$ is locally finite, and so  $\mathrm{GL}_n(R)$ is locally finite.
	
	(4) If $R/J$ has no zero divisors, then $R/J$ is a finite division ring, and by the Wedderburn Little Theorem, $R/J$ is a field. By Lemma \ref{lem:7.1}, $R^\times/G(J)\cong (R/J)^\times$, so the group $R^\times/G(J)$ is abelian, which implies that  $[R^\times,R^\times]\subseteq G(J).$
\end{proof}
\begin{lemma}\label{lem:7.4} Let $R$ be a semiprimary ring with the Jacobson radical $J,$ and $n$ a positive integer. Then, $\mathrm{JL}_n(R)$ is a  nilpotent normal subgroup of $\mathrm{GL}_n(R),$ and $$\mathrm{GL}_n(R)/\mathrm{JL}_n(R)\cong \mathrm{GL}_n(R/J).$$ In particular, $G(J)$ is a nilpotent normal subgroup of the unit group $R^\times$ and $$R^\times/G(J)\cong (R/J)^\times.$$
\end{lemma}
\begin{proof} The result follows immediately from Part (3) of Lemma~\ref{lem:7.2} because the Jacobson radical of a semiprimary ring is nilpotent. 
\end{proof}

\begin{theorem}\label{th:7.5} Let $R$ be a semiprimary ring with the Jacobson radical $J,$ and $n$ a positive integer. Then, the following assertions hold: 
	\begin{itemize}
		\item [(1)] If $R^\times$ has finite special rank, then $R^\times$ is nilpotent-by-(abelian-by-finite), and $$R/J\cong \prod_{i=1}^{r}R_i,$$ where for each $i$, either $R_i$ is a locally finite field or it is a matrix ring $\mathrm{M}_{n_i}(F_i)$ of degree $n_i\geq 2$ over a finite field $F_i$. Consequently, $R^\times$ is solvable-by-finite.
		\item [(2)] If $n\geq 2$ and the general linear group $\mathrm{GL}_n(R)$ has finite co-central rank, then $\mathrm{GL}_n(R)$ is nilpotent-by-finite, and  $$\mathrm{M}_n(R)/J(\mathrm{M}_n(R))\cong\mathrm{M}_n(R/J)\cong\prod_{i=1}^{r} \mathrm{M}_{n_i}(F_i),$$ where each $F_i$ is a finite field and $n_i\geq 2.$	
	\end{itemize}	
\end{theorem}
\begin{proof} (1) By Lemma~\ref{lem:7.4}, $G(J)$ is a nilpotent normal subgroup of the unit group $R^\times$ and $R^\times/G(J)\cong (R/J)^\times.$ Assume that $R^\times$ has finite special rank. Then, the quotient group $R^\times/G(J)$ also has finite special rank, and so does the unit group $(R/J)^\times$. Then, in view of Theorem~\ref{th:6.3}, $(R/J)^\times$ is abelian-by-finite, and $$R/J\cong \prod_{i=1}^{r}R_i,$$ where for each $i$, either $R_i$ is a locally finite field or it is a matrix ring $\mathrm{M}_{n_i}(F_i)$ of degree $n_i\geq 2$ over a finite field $F_i$. From the fact $R^\times/G(J)\cong (R/J)^\times$, it follows that $R^\times/G(J)$ is abelian-by-finite, and so $R^\times$ is nilpotent-by-(abelian-by-finite).
	
(2) If the general linear group $\mathrm{GL}_n(R)$ has finite co-central rank, then the quotient group $\mathrm{GL}_n(R)/\mathrm{JL}_n(R)$ has finite co-central rank. Again by Lemma~\ref{lem:7.2}, $\mathrm{JL}_n(R)$ is a nilpotent normal subgroup of the group $\mathrm{GL}_n(R),$ and $$\mathrm{GL}_n(R)/\mathrm{JL}_n(R)\cong \mathrm{GL}_n(R/J).$$
	Thus, the general linear group $\mathrm{GL}_n(R/J)$ has finite co-central rank. Hence, in view of Theorem~\ref{th:6.3}, the group $\mathrm{GL}_n(R/J)$ is finite, and $\mathrm{M}_n(R/J)\cong\prod_{i=1}^{r} \mathrm{M}_{n_i}(F_i),$ where each $F_i$ is a finite field and $n_i\geq 2.$ Thus, the quotient group $\mathrm{GL}_n(R)/\mathrm{JL}_n(R)$ is finite. Consequently, the general linear group $\mathrm{GL}_n(R)$ is nilpotent-by-finite. Finally, by Lemma~\ref{lem:7.2}, we get that $\mathrm{M}_n(R)/J(\mathrm{M}_n(R))\cong\mathrm{M}_n(R/J)\cong\prod_{i=1}^{r} \mathrm{M}_{n_i}(F_i).$
\end{proof}
\begin{corollary}\label{cor:7.6}
	Let $R$ be a semiprimary ring. Then, the unit group $R^\times$ has finite special rank if and only if $R^\times$ is (poly-(locally cyclic))-by-finite.
\end{corollary}
\begin{proof}
Let $R$ be a semiprimary ring. In view of Theorem \ref{th:7.5}, the unit group $R^\times$ is nilpotent-by-(abelian-by-finite). 
	It is easy to see that every nilpotent-by-(abelian-by-finite) group is solvable-by-finite.	The result follows from Theorem~\ref{th:3.5}.
\end{proof}
\begin{lemma}\label{lem:7.7} Let $R$ be a semiprimary ring, $J$ the Jacobson radical of $R,$ and $n$ a positive integer. If $G$ is a subgroup of finite co-central rank in the general linear group $\mathrm{GL}_n(R),$ then $G$ contains a normal nilpotent subgroup $N$ of finite co-central rank such that the quotient group $G/N$ is isomorphic to a subgroup $L$ of finite co-central rank in the general linear group $\mathrm{GL}_n(R/J).$
\end{lemma}
\begin{proof} By Lemma~\ref{lem:7.4}, $\mathrm{JL}_n(R)$ is a  nilpotent normal
	subgroup of $\mathrm{GL}_n(R),$ and $$\mathrm{GL}_n(R)/\mathrm{JL}_n(R)\cong \mathrm{GL}_n(R/J).$$ Pick $N=G\cap \mathrm{JL}_n(R)$ and  $L=\mathrm{JL}_n(R)G/\mathrm{JL}_n(R)$. Then, $N$ is a normal nilpotent subgroup of finite co-central rank in $G,$ and $G/N\cong L.$ Since the group $G$ has finite co-central rank, so does $G/N.$ Thus, $L$ has finite co-central rank in $\mathrm{GL}_n(R)/\mathrm{JL}_n(R).$ Identifying the group $\mathrm{GL}_n(R)/\mathrm{JL}_n(R)$ with the group $\mathrm{GL}_n(R/J)$, we can conclude that $L$ is a subgroup of finite co-central rank in the group $\mathrm{GL}_n(R/J).$
\end{proof}
Recall that a group $G$ is called \textit{$r$-step polynilpotent} if there exists a normal series $$G=G_0\ge G_1\ge G_2\ge \cdots\ge G_r=1$$ whose factors all are nilpotent (see~\cite{Pa_Mclain_1959}). We observe that a $2$-step polynilpotent group is just metanilpotent, and that every $r$-step polynilpotent group is solvable. The symmetric group $S_3$ is $2$-step polynilpotent, but not nilpotent. Y. Sysak and A. Tresch~\cite[Theorem A]{Pa_SyTr_2001} shows that every locally nilpotent group $G$ of finite co-central rank is hypercentral. In addition, if $G$ is torsion-free, then $G$ is nilpotent of class at most $r_c(G)+1$. Here, we show that every locally nilpotent linear group over a semiprimary ring of finite co-central rank is $3$-step polynilpotent. 
\begin{theorem}\label{th:7.8} Let $R$ be a semiprimary ring, and $n$ a positive integer. If $G$ is a locally nilpotent subgroup of finite co-central rank in the general linear group $\mathrm{GL}_n(R),$ then $G$ is a $3$-step polynilpotent group.
\end{theorem} 
\begin{proof} According to Lemma~\ref{lem:7.7}, $G$ contains a normal nilpotent subgroup $N$ of finite co-central rank such that the quotient group $G/N$ is isomorphic to a subgroup $L$ of finite co-central rank in the general linear group $\mathrm{GL}_n(R/J),$ where $J=J(R)$. Since $G$ is locally nilpotent, the quotient group $G/N$ is locally nilpotent, and so $L$ is locally nilpotent, too. Hence, according to Theorem~\ref{th:6.4}, $L$ is metanilpotent, and therefore $G/N$ is metanilpotent. Thus, we conclude that $G$ is a $3$-step polynilpotent. 
\end{proof}
\begin{theorem}\label{th:7.9} Let $R$ be a semiprimary ring,  and $n$ a positive integer. If $G$ is a locally solvable subgroup of finite co-central rank in the general linear group $\mathrm{GL}_n(R),$ then $G$ is a solvable group.
\end{theorem}
\begin{proof} By Lemma~\ref{lem:7.7}, $G$ contains a normal nilpotent subgroup $N$ of finite co-central rank such that $G/N$ is isomorphic to a subgroup $L$ of finite co-central rank in the general linear group $\mathrm{GL}_n(R/J),$ where $J=J(R)$. Since $G$ is locally solvable, so is $G/N.$ Thus, $L$ is locally solvable. By Theorem~\ref{th:6.4}, $L$ is solvable, and so the quotient group $G/N$ is solvable. Since $N$ is nilpotent, we conclude that $G$ is solvable. 
\end{proof}
\begin{corollary}\label{cor:7.10} Let $R$ be a semiprimary ring, and $n$ a positive integer. Assume that $G$ is a subgroup of finite co-central rank in the general linear group $\mathrm{GL}_n(R).$ Then, the following conditions are equivalent.
	\begin{enumerate}
		\rm\item\textit{$G$ is residually solvable.}
		\item\textit{$G$ is locally (residually solvable).}
		\item\textit{$G$ is solvable.}
		\item\textit{$G$ is locally solvable.}
		\item\textit{$G$ is hyperabelian.}
		\item\textit{$G$ is radical.}
		\item\textit{$G$ is locally radical.}
	\end{enumerate}
\end{corollary}
\begin{proof} The result follows from~\cite[Lemma 15]{Pa_Tr_2004}, Theorem~\ref{th:7.9}, and Theorem~\ref{th:2.5}.
\end{proof}
\begin{theorem}\label{th:7.11} Let $R$ be a semiprimary ring, $n$ a positive integer, and $G$ a subgroup of the general linear group $\mathrm{GL}_n(R).$ Then, the following statements hold:
	\begin{itemize}
		\item [(1)] If $G$ is locally generalized radical of finite co-central rank, then $G$ contains a solvable normal subgroup $H$ of finite co-central rank such that the quotient group $G/H$ is finite. In particular, $G$ is solvable-by-finite.
		\item [(2)] If $G$ is Noetherian and $G$ contains a solvable normal subgroup $N$ of finite co-central rank such that $G/N$ is finite, then $G$ is polycyclic-by-finite. 
		\item [(3)] $G$ is locally generalized radical of finite special rank if and only if $G$ contains a solvable normal subgroup $H$ of finite special rank such that $G/H$ is finite.
		\item [(4)] $G$ is locally generalized radical of finite special rank if and only if $G$ is (poly-(locally cyclic))-by-finite.
	\end{itemize}
\end{theorem}
\begin{proof} (1) Suppose that $G$ is locally generalized radical of finite co-central rank. In view of Theorem~\ref{th:3.3}, $G$ is (locally solvable)-by-finite. Then, $G$ contains a locally solvable normal subgroup, say $H$  such that the quotient group $G/H$ is finite. Being a subgroup of a group of finite co-central rank,  $H$ is itself a group of finite co-central rank, and according to Theorem~\ref{th:7.9}, $H$ is solvable, and so $G$ is solvable-by-finite.
	
	(2) Suppose that $G$ is Noetherian and contains a solvable normal subgroup $N$ of finite co-central rank such that $G/N$ is finite. Being a subgroup of a Noetherian group, $N$ is itself a Noetherian group. Therefore, $N$ is a Noetherian solvable group, and by ~\cite[Lemma 2]{Zassenhaus_1969}, $N$ is polycyclic, which implies that $N$ has finite special rank. Thus, in view of~\cite[Lemma 1]{Pa_ChBiHa_22}, $G$ has finite special rank, and, consequently, the co-central rank of $G$ is finite. Since $N$ is polycyclic and $G/N$ is finite, $G$ is polycyclic-by-finite. 
	
	(3) Assume that $G$ is locally generalized radical of finite special rank. Then, by conclusion of (1), $G$ contains a solvable normal subgroup $H$ such that $G/H$ is finite. Being a subgroup of a group of finite special rank, $H$ has finite special rank. The converse follows from~\cite[Lemma 1]{Pa_ChBiHa_22}. 
	
	(4) The result follows from the conclusion of (3) and Theorem~\ref{th:3.5}. 
\end{proof}
Combining Theorem~\ref{th:7.11} and Corollary~\ref{cor:7.10}, we get the following corollary.
\begin{corollary}\label{cor:7.12} Let $R$ be a semiprimary ring, and $n$ a positive integer. Assume that $G$ is a subgroup of finite co-central rank in the general linear group $\mathrm{GL}_n(R).$ Then, the following conditions are equivalent:
	\begin{itemize}
		\item [(1)] $G$ is solvable-by-finite.
		\item [(2)] $G$ is hyperabelian-by-finite.
		\item [(3)] $G$ is (locally solvable)-by-finite.
		\item [(4)] $G$ is (residually solvable)-by-finite.
		\item [(5)] $G$ is (locally solvable)-by-(locally finite).
		\item [(6)] $G$ is radical-by-finite.
		\item [(7)] $G$ is (locally radical)-by-finite.
		\item [(8)] $G$ is locally (solvable-by-finite).
		\item [(9)] $G$ is locally nearly radical.
		\item [(10)] $G$ is nearly radical.
		\item [(11)] $G$ is generalized radical.
		\item [(12)] $G$ is locally generalized radical.
	\end{itemize}
\end{corollary}
\begin{corollary}\label{cor:7.13} Let $R$ be a semiprimary ring and $n$ a positive integer. Assume that $G$ a subgroup of the general linear group $\mathrm{GL}_n(R).$ If $G$ is locally (residually finite) of finite co-central rank, then $G$ is solvable-by-finite.
\end{corollary}
\begin{proof} The result follows from Theorem~\ref{th:3.4} and Corollary~\ref{cor:7.12}.
\end{proof}
\begin{corollary}\label{cor:7.14}  Let $R$ be a semiprimary ring, and $n$ a positive integer. Assume that $G$ is a subgroup of the general linear group $\mathrm{GL}_n(R).$ If $G$ is locally (residually finite) of finite special rank, then $G$ is (poly-(locally cyclic))-by-finite.
\end{corollary}
\begin{proof} The result follows from Corollary~\ref{cor:7.13} and Theorem~\ref{th:3.5}.
\end{proof}
\section{Linear groups over locally finite algebras}\label{S8}

Let $A$ be an algebra over a field $F$. Recall that an element $a\in A$ is \textit{algebraic} over $F$ if $a$ is a root of some non-zero polynomial $p[t]\in F[t]$. A non-empty subset $S$ of $A$ is \textit{algebraic} over $F$ if every its element is algebraic over $F$. If the algebra $A$ is algebraic over $F$, then sometimes we say that $A$ is an \textit{algebraic algebra}. Recall also that an algebra $A$ over a field $F$ is called a \textit{locally finite algebra} if every its finite subset generates a finite-dimensional subalgebra over $F.$ Clearly, every locally finite algebra is algebraic. The converse is not true in general. However, I. Kaplansky and A. Shirshov showed that every algebraic $\mathrm{PI}$-algebra is locally finite (see, e.g. ~\cite[Ch.~10, \S12, Theorem 1]{Bo_Jacobson_1964}). In this section, we describe the structure of linear groups over locally finite algebras of finite co-central rank. Assume that $G$ is a linear group over a locally finite algebra $A.$ We show that if $G$ has finite co-central rank, then $G$ is (locally solvable)-by-finite (see Theorem~\ref{th:8.1}). Also, it is proved that if $G$ is finitely generated, then $G$ has finite special rank if and only if $G$ is (poly-(locally cyclic))-by-finite (see Corollary~\ref{cor:8.3}). Finally, we prove that if $G$ is finitely generated irreducible, then the automorphism group $\mathrm{Aut}(G)$ has finite co-central rank if and only if it has finite special rank. In this case, the group $G$ has finite special rank, and therefore $G$ has finite co-central rank (see Theorem~\ref{th:8.6}).

\begin{theorem}\label{th:8.1} Let $A$ be a locally finite algebra over a field $F,$ $n$ a positive integer, and $G$ a subgroup of the general linear group $\mathrm{GL}_n(A).$ If $G$ has finite co-central rank, then $G$ is (locally solvable)-by-finite. Consequently, $G$ contains a normal locally solvable subgroup $N$ of finite co-central rank such that the quotient group $G/N$ is finite. Additionally, if $G$  is torsion-free, then $G$ is solvable-by-finite.
\end{theorem}
\begin{proof} Assume that $G$ is a subgroup of the general linear group $\mathrm{GL}_n(A)$ with finite co-central rank. Let $H=\langle a_1,a_2,\ldots, a_r\rangle$ be a finitely generated subgroup of $G$ with $a_i=(a_{st}^i),$ and let $S$ be the set of all entries $a_{st}^i$ of all matrices $a_i$. Let $B$ be the subalgebra of $A$ generated by the set $S$ over $F.$ Since $A$ is a locally finite algebra over a field $F,$ $B$ is a finite-dimensional algebra over $F$. Clearly, $H$ is a finitely generated subgroup of $\mathrm{GL}_n(B).$ If the dimension $\dim_FB=r,$ then $B$ can be embedded into the matrix ring $\mathrm{M}_r(F),$ and so the matrix ring $\mathrm{M}_n(B)$ can be embedded into the matrix ring $\mathrm{M}_{nr}(F).$ Thus, $H$ can be considered as a subgroup of the general linear group $\mathrm{GL}_{nr}(F).$ By Tits alternative, either $H$ contains a non-cyclic free subgroup or $H$ is solvable-by-finite. Being a subgroup of a group of finite co-central rank, it follows that $H$ has finite co-central rank. If $H$ contains a non-cyclic free subgroup, then, by~\cite[Theorem 2.5]{Pa_HaiChua_2025}, $H$ has infinite co-central rank, a contradiction. Thus, we conclude that $H$ is solvable-by-finite, and so $G$ is locally (solvable-by-finite). Therefore, according to Theorem~\ref{th:3.3}, $G$ is (locally solvable)-by-finite. Hence, $G$ contains a  locally solvable normal subgroup $N$ of finite co-central rank such that the quotient group $G/N$ is finite. The final assertion follows from Theorem~\ref{th:3.3}.
\end{proof}
\begin{corollary}\label{cor:8.2} Let $A$ be a locally finite algebra over a field $F,$ $n$ a positive integer. If $G$ is a finitely generated subgroup of finite co-central rank in the general linear group $\mathrm{GL}_n(A)$, then $G$ is solvable-by-finite. Consequently, $G$ has a  finitely generated solvable normal subgroup $N$ of finite co-central rank such that $G/N$ is finite.
\end{corollary}
Combining Theorem~\ref{th:3.3} and Corollary~\ref{cor:8.2}, we get the following corollary.
\begin{corollary}\label{cor:8.3} Let $A$ be a locally finite algebra over a field $F,$ $n$ a positive integer, and $G$ a finitely generated subgroup of the general linear group $\mathrm{GL}_n(A).$ Then, the following conditions are equivalent:
	\begin{itemize}
		\item [(1)] $G$ has finite special rank.
		\item [(2)] $G$ is solvable-by-finite of finite special rank.
		\item [(3)] $G$ contains a  finitely generated solvable normal subgroup $N$ of finite special rank such that the quotient group $G/N$ is finite.
		\item [(4)] $G$ is (poly-(locally cyclic))-by-finite.
	\end{itemize}
\end{corollary}
\begin{corollary}\label{cor:8.4} Let $D$ be a weakly locally finite division ring, and $n$ a positive integer. If $G$ is a subgroup of finite co-central rank in the general linear group $\mathrm{GL}_n(D)$, then $G$ is solvable-by-finite. Consequently, $G$ contains a normal solvable subgroup $N$ of finite co-central rank such that the quotient group $G/N$ is finite.
\end{corollary}
\begin{proof} Let $H=\langle a_1, a_2, \ldots, a_r\rangle$ be a finitely generated subgroup of $G$. Denote by $S$ the set of all entries of all matrices $a_1, a_2, \ldots, a_r$, and by $D_1$ the division subring of $D$ generated by $S$. Then, $D_1$ is a centrally finite division ring. Clearly, $H$ is a subgroup of the general skew linear group $\mathrm{GL}_n(D_1)$. Viewing $D_1$ as an algebra over its center $Z(D_1)$, according to Theorem \ref{th:8.1}, $H$ is (locally solvable)-by-finite. Since $H$ is finitely generated, it follows that $H$ is solvable-by-finite. Hence, $G$ is locally (solvable-by-finite). Now, by~\cite[Corollary 3.6]{Pa_ChNaHa_24}, $G$ is solvable-by-finite. Being a subgroup of a group of finite co-central rank, $N$ also is of finite co-central rank, and the proof of the corollary is now complete. 
\end{proof}
Combining Theorem~\ref{th:3.3} and Corollary~\ref{cor:8.4}, we get the following corollary. 
\begin{corollary}\label{cor:8.5} Let $D$ be a weakly locally finite division ring, $n$ a positive integer, and $G$ a subgroup of the general linear group $\mathrm{GL}_n(D).$ Then, the following conditions are equivalent:
	\begin{itemize}
		\item [(1)] $G$ has finite special rank.
		\item [(2)] $G$ contains a  solvable normal subgroup $N$ of finite special rank such that the quotient group $G/N$ is finite.
		\item [(3)] $G$ is solvable-by-finite of finite special rank.
		\item [(4)] $G$ is (poly-(locally cyclic))-by-finite.
	\end{itemize}
\end{corollary}
We devote the remaining part of this section to study the automorphism group of a finitely generated linear group over a locally finite algebra with finite co-central rank. Let $G$ be a group,  $Z(G)$ and $\mathrm{Aut}(G)$ be the center and  the automorphism group of $G$ respectively. Recall that the inner automorphism group $\mathrm{Inn}(G)$ is normal in $\mathrm{Aut}(G),$ and $\mathrm{Inn}(G)$ is isomorphic to $G/Z(G).$ The group $\mathrm{Aut}(G)/\mathrm{Inn}(G)$ is said to be the \textit{outer automorphism group} of $G$ and is denoted by $\mathrm{Out}(G).$ 

\begin{theorem}\label{th:8.6} Let $A$ be a locally finite algebra over a field $F,$ $n$ a positive integer, and $G$ a finitely generated irreducible subgroup of the general linear group $\mathrm{GL}_n(A).$ If $\mathrm{Aut}(G)$ has finite co-central rank, then $G$ has finite special rank. Moreover, the finite special rank of $\mathrm{Aut}(G)$ is finite.
\end{theorem}
\begin{proof} Since $A$ is a locally finite algebra over $F$, and $G$ is a finitely generated subgroup of $\mathrm{GL}_n(A),$ it is easy to see that $G$ can be embedded into the general linear group $\mathrm{GL}_m(F)$ for some $m\geq 1.$ Thus, by a theorem of Mal'cev~\cite{Pa_mal'cev_1940}, the group $G$ is residually finite. Hence, according to a theorem of Baumslag~\cite[Theorem~ 1]{Pa_Baumslag_1963}, the automorphism group $\mathrm{Aut}(G)$ is residually finite. If $\mathrm{Aut}(G)$ has finite co-central rank, then, it follows from Theorem~\ref{th:3.4} that $\mathrm{Aut}(G)$ is (locally solvable)-by-finite. Being a subgroup of a (locally solvable)-by-finite group, the inner automorphism group $\mathrm{Inn}(G)$ is also (locally solvable)-by-finite. Since $G/Z(G)$ is isomorphic to $\mathrm{Inn}(G),$ and $G$ is finitely generated, it follows that $G/Z(G)$ is solvable-by-finite, and so $G$ is solvable-by-finite. Then, $G$ contains a  finitely generated solvable normal subgroup $H$ such that $G/H$ is finite. Being a subgroup of a irreducible linear group, $H$ is irreducible. Then, according to~\cite[Theorem 1.4.6]{Bo_Dixon_2017}, $H$ contains an abelian normal subgroup $K$ such that the quotient group $H/K$ is finite. Since $H$ is finitely generated and $H/K$ is finite, it follows that $K$ is finitely generated abelian, and so $K$ is polycyclic. Hence, $H$ is a polycyclic-by-finite group. Recall that $G/H$ is finite, and observe that every finite group is obviously abelian-by-finite, and so is polycyclic-by-finite. It is known that the property of polycyclic-by-finite is preserved under extensions (\cite[Proposition~5.7]{Bo_SilberBAdd_2021}). Hence, it follows that $G$ is polycyclic-by-finite, which implies that $G$ has finite special rank. Finally, we shall prove that the automorphism group $\mathrm{Aut}(G)$ has finite special rank. Indeed, since $\mathrm{Aut}(G)$ is (locally solvable)-by-finite, $\mathrm{Aut}(G)$ contains a locally solvable normal subgroup $M$ such that $\mathrm{Aut}(G)/M$ is finite. By~\cite[3.2.4]{Bo_Lennox_2004}, $M$ is polycyclic, and so $\mathrm{Aut}(G)$ is polycyclic-by-finite. Thus, $\mathrm{Aut}(G)$ has finite special rank.  
\end{proof}
\begin{theorem}\label{th:8.7} Let $A$ be a locally finite algebra over a field $F,$  $n$ a positive integer, and $G$  a finitely generated irreducible subgroup of the general linear group $\mathrm{GL}_n(A).$ Then, the following conditions are equivalent:
	\begin{itemize}
		\item [(1)] $G$ has finite co-central rank.
		\item [(2)] $G$ is polycyclic-by-finite.
		\item [(3)] $G$ has finite special rank.
		\item [(4)] $\mathrm{Inn}(G)$ has finite special rank.
		\item [(5)] $\mathrm{Inn}(G)$ has finite co-central rank.
		\item [(6)] $\mathrm{Inn}(G)$ is polycyclic-by-finite.
	\end{itemize}
\end{theorem}
\begin{proof} As we have noted in the proof of Theorem \ref{th:8.6}, $G$ can be viewed as 
	a linear group over the field $F.$ By Tits alternative, either $G$ is solvable-by-finite or $G$ contains a non-cyclic free subgroup $L.$ 
	
	$(1)\Rightarrow (2)$. Suppose that $G$ has finite co-central rank. By \cite[Theorem 2.5]{Pa_HaiChua_2025}, $G$ must be solvable-by-finite. Let $N$ be a solvable normal subgroup of $G$ such that $G/N$ is finite. Then, $N$ is a finitely generated irreducible group, and according to~\cite[Theorem 1.4.6]{Bo_Dixon_2017}, $N$ contains an abelian normal subgroup $P$ such that the quotient group $N/P$ is finite. Because $P$ is finitely generated abelian group, it is polycyclic, and so $N$ is polycyclic-by-finite. Since $G/N$ is finite and by \cite[Proposition~5.7]{Bo_SilberBAdd_2021}, the property of polycyclic-by-finite is preserved under extensions, we conclude that $G$ is polycyclic-by-finite, and so (2) holds.
	
	$(2)\Rightarrow (3)$. This is trivial.
	
	$(3)\Rightarrow (4)$. Recall that $\mathrm{Inn}(G)\cong G/Z(G)$. Hence, if $G$ has finite special rank, then so does $G/Z(G)$, and consequently, $\mathrm{Inn}(G)$ has finite special rank.
	
	$(4)\Rightarrow (5)$. This is trivial.
	
	$(5)\Rightarrow (6)$. The result follows from \cite[Theorem 2.5]{Pa_HaiChua_2025}.
	
	$(6)\Rightarrow (1)$. Assume that $\mathrm{Inn}(G)$ is polycyclic-by-finite. Since $G/Z(G)\cong \mathrm{Inn}(G)$, $G/Z(G)$ is polycyclic-by-finite, and so the special rank of $G/Z(G)$ is finite. Now, according to~\cite[Lemma 3.2]{Pa_ChNaHa_24}, $G$ has finite co-central rank. 
\end{proof}
\begin{corollary}\label{cor:8.8} Let $A$ be a locally finite algebra over a field $F,$ $n$ a positive integer, and $G$ is a finitely generated irreducible subgroup of finite co-central rank in the general linear group $\mathrm{GL}_n(A)$. Then, the following assertions are equivalent:
	\begin{itemize}
		\item [(1)] $\mathrm{Aut}(G)$ has finite co-central rank.
		\item [(2)] $\mathrm{Aut}(G)$ has finite special rank.
		\item [(3)] $\mathrm{Out}(G)$ has finite special rank.
		\item [(4)] $\mathrm{Out}(G)$ has finite co-central rank.
	\end{itemize}
\end{corollary}
\begin{proof} In view of Theorem~\ref{th:8.6}, it suffices to show that $(4)$ implies (1). Thus, suppose that $(4)$ holds. Since $G$ is a finitely generated irreducible subgroup of finite co-central rank in the general linear group $\mathrm{GL}_n(A)$, $G$ is polycyclic-by-finite by Theorem~\ref{th:8.7}. Then, the automorphism group $\mathrm{Aut}(G)$ either is polycyclic-by-finite or contains a non-cyclic free subgroup (see~\cite{Pa_Eick_2003}). We claim that the latter case cannot occur. Indeed, suppose by contrary that the group $\mathrm{Aut}(G)$ contains a non-cyclic free subgroup, say $L$. Consider the isomorphism
	$$L/(L\cap \mathrm{Inn}(G)\cong \mathrm{Inn}(G)L/\mathrm{Inn}(G).$$ 
	If $L\cap \mathrm{Inn}(G)$ is non-trivial, then it is a free group. Hence, by \cite[Lemma 2.3]{Pa_HaiChua_2025},  $L\cap \mathrm{Inn}(G)$ is an infinite cyclic subgroup of $L$, and according to~\cite[Proposition~3.12]{Bo_LyPa_2001}, $L/(L\cap \mathrm{Inn}(G))$ is finite. Then, by \cite[Lemma 2.2]{Pa_HaiChua_2025}, it follows that $L$ is an infinite cyclic group, a contradiction. Now, suppose that $L\cap \mathrm{Inn}(G)=1$. Then, $\mathrm{Inn}(G)L/\mathrm{Inn}(G)$ is a non-cyclic free subgroup of $\mathrm{Out}(G),$
	and according to~\cite[Theorem 2.5]{Pa_HaiChua_2025}, $\mathrm{Out}(G)$ has infinite co-central rank,  again contradiction. Thus, the claim is shown. Hence, we conclude that $\mathrm{Aut}(G)$ is polycyclic-by-finite. This shows that  $\mathrm{Aut}(G)$ has finite special rank, and so it has finite co-central rank. 
\end{proof}
\section{Linear groups over $\mathrm{PI}$-algebras}\label{S9}

Let $A$ be a $\mathrm{PI}$-algebra over a field $F.$ For an integer $n\geq 1,$ the matrix ring $\mathrm{M}_n(A)$ is also a $\mathrm{PI}$-algebra over $F.$ The subgroups of the general linear group $\mathrm{GL}_n(A)$ is sometimes called \textit{$\mathrm{PI}$-groups} (see~\cite[Definition 3.1]{Pa_Plotkin_2005}). In this section, we describe the structure of linear groups over $\mathrm{PI}$-algebras with finite co-central rank. 

\begin{theorem}\label{th:9.1} Let $A$ be a $\mathrm{PI}$-algebra, $n$ a positive integer, and $G$ a subgroup of the general linear group $\mathrm{GL}_n(A).$ If $G$ has finite co-central rank, then $G$ is (locally solvable)-by-finite. Additionally, if $G$ is torsion-free, then $G$ is solvable-by-finite.
\end{theorem} 
\begin{proof} Assume that $G$ is a subgroup of the general linear group $\mathrm{GL}_n(A).$ Then, according to a result of Plotkin~\cite[Proposition 3.1]{Pa_Plotkin_2005}, $G$ has a normal series 
	$$1\triangleleft N\triangleleft H\triangleleft G,$$ where $N$ is generated by the nilpotent normal subgroups in $G,$ $H$ is locally nilpotent, and $G/H$ is a linear group over a cartesian sum of fields. Moreover, as it was shown in the proof of \cite[Proposition 3.1]{Pa_Plotkin_2005}, $G/H$ is a subgroup of a  subdirect product of the general linear groups $\mathrm{GL}_n(K_i)$ over fields $K_i$. 
	
	For every $i\in I,$ let 
	$$\pi_i: \prod_{i\in I}\mathrm{GL}_n(K_i)\longrightarrow \mathrm{GL}_n(K_i)$$ be the canonical projection of the direct product $\prod_{i\in I}\mathrm{GL}_n(K_i)$ to the group $\mathrm{GL}_n(K_i)$. Assume that $G$ has finite co-central rank. Then, both the groups $G/H$ and $H$ have finite co-central rank. We claim that $G/H$ is a locally (residually finite) group. Indeed, let $L$ be a finitely generated subgroup of $G/H.$ Then, the image $\pi_i(L)$ is finitely generated in $\mathrm{GL}_n(K_i)$, and according to a theorem of Mal'cev~\cite{Pa_mal'cev_1940}, $\pi_i(L)$ is residually finite. Now, by \cite[Proposition~ 2.2.2]{Bo_SilberCoor_2010}, the direct product $P=\prod_{i\in I} \pi_i(L)$ is residually finite. 
	Since $L$ is a subgroup of $P$, and $P$ is a residually finite group, in view of  \cite[Propostion 2.2.1]{Bo_SilberCoor_2010}, $L$ is residually finite. Hence, $G/H$ is locally (residually finite) as claimed. In view of Theorems~\ref{th:3.4}, $G/H$ is (locally solvable)-by-finite, and so by Theorem \ref{th:3.3}, $G/H$ is radical-by-finite. On the other hand, observe that $H$ is radical. Now, in view of Proposition~\ref{pro:2.4}, we get that $G$ is radical-by-finite. Again by Theorem~\ref{th:3.3}, $G$ is (locally solvable)-by-finite. The final assertion follows from Theorem~\ref{th:3.3}, and the proof of the theorem is complete.
\end{proof}
\begin{corollary}\label{cor:9.2} Let $A$ be a $\mathrm{PI}$-algebra, $n$ a positive integer, and $G$  a finitely generated subgroup of the general linear group $\mathrm{GL}_n(A).$ If $G$ has finite co-central rank, then $G$ is solvable-by-finite. 
\end{corollary}
\begin{proof} Assume that $G$ is a finitely generated subgroup of the general linear group $\mathrm{GL}_n(A).$ If $G$ has finite co-central rank, then, in view of Theorem~\ref{th:9.1}, $G$ is (locally solvable)-by-finite. Hence, $G$ contains a  locally solvable normal subgroup $N$ such that the quotient group $G/N$ is finite. Since $G$ is finitely generated, and $G/N$ is finite, it follows that $N$ is finitely generated, and so its is solvable. Hence, $G$ is solvable-by-finite, as desired.
\end{proof}
\begin{corollary}\label{cor:9.3} Let $A$ be a $\mathrm{PI}$-algebra, $n$ a positive integer, and $G$ a subgroup of the general linear group $\mathrm{GL}_n(A).$ If $G$ has finite special rank, then $G$ is locally (poly-(locally cyclic))-by-finite. Furthermore, if $G$ is finitely generated, then $G$ has finite special rank if and only if $G$ is poly-(locally cyclic)-by-finite.
\end{corollary}
\begin{proof} Assume that $G$ has finite special rank. Then, $G$ has finite co-central rank. Let $H$ be a finitely generated subgroup of $G$. In view of Corollary \ref{cor:9.2}, $H$ is solvable-by-finite, and so by  Theorem~\ref{th:3.5}, $H$ is (poly-(locally cyclic))-by-finite. Hence, $G$ is locally (poly-(locally cyclic))-by-finite. The final assertion is obvious.
\end{proof}

\begin{theorem}\label{th:9.4} Let $A$ be an algebraic $\mathrm{PI}$-algebra over a field $F$,  $n$ a positive integer, and  $G$ a finitely generated irreducible subgroup of the general linear group $\mathrm{GL}_n(A).$ Then, the following statements hold:
	\begin{itemize}
		\item [(1)] $G$ has finite co-central rank if and only if $G$ has finite special rank. In this case, the group $G$ is polycyclic-by-finite.
		\item [(2)] $\mathrm{Inn}(G)$ has finite co-central rank if and only if $\mathrm{Inn}(G)$ has finite special rank. In this case, the group $\mathrm{Inn}(G)$ is polycyclic-by-finite.
		\item [(3)] $\mathrm{Aut}(G)$ has finite co-central rank if and only if $\mathrm{Aut}(G)$ has finite special rank. In this case, the group $G$ has finite co-central rank.
		\item [(4)] If $G$ has finite co-central rank, then $\mathrm{Out}(G)$ has finite co-central rank if and only if $\mathrm{Out}(G)$ has finite special rank.
	\end{itemize}	
\end{theorem}
\begin{proof} By the result of I. Kaplansky and A. Shirshov, $A$ is a locally finite algebra (see, e.g. ~\cite[Ch.~10, \S12, Theorem 1]{Bo_Jacobson_1964}). Hence, the assersions $(1)$ and $(2)$ follow from Theorem~\ref{th:8.7}, $(3)$ follows from Theorem~\ref{th:8.6}, and the final assertion $(4)$ follows from Corollary~\ref{cor:8.8}.
\end{proof}
Recall that a PI-algebra is \textit{affine} if it is finitely generated. Theorem \ref{th:9.4} admits the following corollary.
\begin{corollary}\label{cor:9.5}
	Let $A$ be an algebraic affine $\mathrm{PI}$-algebra over a field $F$, $n$ a positive integer, and  $G$ a finitely generated irreducible subgroup of the general linear group $\mathrm{GL}_n(A).$ Then, the following statements hold:
	\begin{itemize}
		\item [(1)] $G$ has finite co-central rank if and only if $G$ has finite special rank. In case this, the group $G$ is polycyclic-by-finite.
		\item [(2)] $\mathrm{Inn}(G)$ has finite co-central rank if and only if $\mathrm{Inn}(G)$ has finite special rank. In case this, the group $\mathrm{Inn}(G)$ is polycyclic-by-finite.
		\item [(3)] $\mathrm{Aut}(G)$ has finite co-central rank if and only if $\mathrm{Aut}(G)$ has finite special rank. In case this, the group $G$ has finite co-central rank.
		\item [(4)] If $G$ has finite co-central rank, then $\mathrm{Out}(G)$ has finite co-central rank if and only if $\mathrm{Out}(G)$ has finite special rank. 
	\end{itemize}
\end{corollary}
\begin{theorem}\label{th:9.6} Let $A$ be an algebraic affine $\mathrm{PI}$-algebra over a field $F$, $n$ a positive integer, and  $G$  a subgroup of the general linear group $\mathrm{GL}_n(A).$ Then, the following statements hold:
	\begin{itemize}
		\item [(1)] If $G$ has finite co-central rank, then $G$ is solvable-by-finite.
		\item [(2)] $G$ has finite special rank if and only if $G$ has a solvable normal subgroup $N$ of finite special rank such that the quotient group $G/N$ is finite.
		\item [(3)] $G$ has finite special rank if and only if $G$ is (poly-(locally cyclic))-by-finite.
	\end{itemize}	
\end{theorem}
\begin{proof} Assume that $A$ is an algebraic affine $\mathrm{PI}$-algebra over a field $F$. Then, by~\cite[Corollary 3]{Pa_BelovRowenVishne_2006}, $A$ is a finite-dimensional algebra over $F.$ Let $r=\dim_FA$ stand for the dimension of this vector space. Then, $A$ can be considered as a subring of the matrix ring $\mathrm{M}_r(F)$. Consequently, the the matrix ring $\mathrm{M}_n(A)$ can be considered as a subring of the matrix ring $\mathrm{M}_{nr}(F)$ for each positive integer $n$, then by the obvious way, the general linear group $\mathrm{GL}_n(A)$ can be embedded into the general linear group $\mathrm{GL}_{nr}(F)$. Hence, $G$ can be considered as a subgroup of $\mathrm{GL}_{nr}(F).$ 
	
	(1) If $G$ has finite co-central rank, then, according to Theorem~\ref{th:9.1}, the group $G$ is (locally solvable)-by-finite. Then, $G$ contains a normal locally solvable subgroup $N$ such that the quotient group $G/N$ is finite. Hence, by a famous theorem of Zassenhaus~\cite{Zassenhaus_1938}, $N$ is solvable. Consequently, the group $G$ is solvable-by-finite.
	
	(2) follows from the conclusion of (1).
	
	(3) follows from the conclusion of (1) and Theorem~\ref{th:3.5}.
\end{proof}

\bigskip

{\noindent\textbf{\large{Declarations}} }

\bigskip
{\noindent\textbf{Funding}.} This word is funded by Vietnam National Foundation for Science and
Technology Development (NAFOSTED) under Grant No. 101.04-2025.41

\medskip

{\noindent\textbf{Conflict of Interest.} }The authors have no conflict of interest to declare that are relevant to this article.

\medskip

{\noindent\textbf{Data availability.}} No data was used for the research described in the article.


\begin{thebibliography}{}
	
\bibitem{Pa_Akbari_1999} S. Akbari and M. Mahdavi-Hezavehi, Normal subgroups of $\mathrm{GL}_n(D)$ are not finitely generated, \textit{Proc. Amer. Math. Soc.}, \textbf{128} (6) (1999), 1627--1632,	https://doi.org/10.1090/s0002-9939-99-05182-5.	
	
\bibitem{Pa_Baer_1968} R. Baer, Polyminimaxgruppen. \textit{Math Ann.} \textbf{175} (1968), 1--43.
	
\bibitem{Pa_BaHe_72} R. Baer and H. Heineken, Radical groups of finite abelian subgroup rank, \textit{Illinois J. Math,} \textbf{16} (1972), 533--580, DOI: 10.1215/ijm/1256065541.	

\bibitem{Pa_Baumslag_1963} G. Baumslag, Automorphism groups of residually finite groups, \textit{J. London Math. Soc.} \textbf{38} (1963), 117–118, https://doi.org/10.1112/jlms/s1-38.1.117.	

\bibitem{Pa_BelovRowenVishne_2006} A. K. Belov, L. H. Rowen, and U. Vishne, Normal bases of $\mathrm{PI}$-algebras. \textit{Adv. Appl. Math.}, \textbf{37} (2006), 378-389, https://doi.org/10.1016/j.aam.2005.08.006.

\bibitem{Pa_Ch_57} V. S. Charin, On locally soluble groups of finite rank, \textit{Mat. Sb.} \textbf{41(83)}: 1 (1957), 37--48 (in Russian), http://www.mathnet.ru/eng/agreement.
	
\bibitem{Pa_ChBiHa_22} L. V. Chua, M. H. Bien, and B. X. Hai, A note on skew linear groups of finite rank, \textit{Arch. Math.} \textbf{119} (2022), 113--120, https://doi.org/10.1007/s00013-022-01732-2
	
\bibitem{Pa_Chua-Hai_2026} L. V. Chua and B. X. Hai, Locally generalized radical skew linear groups, \textit{J. Algebra}, \textbf{697} (2026), 854--873, https://doi.org/10.1016/j.jalgebra.2026.03.006.
	
\bibitem{Pa_ChNaHa_24} L. V. Chua, C. M. Nam, and B. X. Hai, Skew linear groups with rank conditions, \textit{J. Algebra}, \textbf{653} (2024), 200-219, https://doi.org/10.1016/j.jalgebra.2024.04.026.

\bibitem{Pa_Chua-Hai_2026_Submitted} L. V. Chua, and B. X. Hai, On locally generalized radical linear groups over rings, \textit{arXiv: 2608-15136 [math RA] 15 Aug 2026.}
	
\bibitem{Pa_dbh_2019} T. T. Deo, M. H. Bien, B. X. Hai, On weakly locally finite division rings, \textit{Acta Math. Vietnam.}  (2019) \textbf{44}, 553--569, https://doi.org/10.1007/s40306-018-0292-x.
	
\bibitem{Bo_Dixon_2017} M. R. Dixon, L. A. Kurdachenko and I. Ya. Subbotin, \textit{Ranks of groups, The tools, characteristics, and restrictions}, Wiley, 2017.
		
\bibitem{Pa_Dixon_2008} M. R. Dixon, Certain rank conditions on groups \textit{Note Math.}, \textbf{28} (2008), 151-175.
	
\bibitem{Pa_GuKu_06} R. Guralnick, B. Kunyavskii, E. Plotkin, and A. Shalev, Thompson-like characterizations of the solvable radical, \textit{J. Algebra} \textbf{300} (2006), 363--375, 	https://doi.org/10.1016/j.jalgebra.2006.03.001.
	
\bibitem{Pa_KuOtSu_2016} L. A. Kurdachenko, J. Otal, and I. Y. Subbotin, Some remarks about groups of finite special rank, \textit{AGTA}, \textbf{1} (2016), 55--76, DOI: 10.4399/97888548908175.
	
\bibitem{Pa_HaiChua_2025} B. X. Hai and L. V. Chua, Skew linear groups with rank conditions, II \textit{J. Algebra}, \textbf{677} (2025), 430-447., https://doi.org/10.1016/j.jalgebra.2025.03.054
	
\bibitem{Pa_Hall_1959} P. Hall, the finiteness of certain soluble group \textit{Proc. London Math. Soc.} (9) \textbf{3} (1959), 595--622, https://doi.org/10.1112/plms/s3-9.4.595.
	
\bibitem{Pa_Hartley_1989} B. Hartley, Free groups in normal subgroups of unit groups and arithmetic groups, Contemp. Math., vol. 93, \textit{Amer. Math. Soc.}, Providence, RI, 1989, pp. 173--177. 
	
\bibitem{Pa_Eick_2003} B. Eick, When is the automorphism group of virtually polycyclic group virtually polycyclic?  \textit{Glasgow. Math. J.} \textbf{45} (2003), 527--533, DOI: 10.1017/S0017089503001423.
	
\bibitem{Pa_Jacobson_1945} N. Jacobson, Structure theory for algebraic algebras of bounded degree, \textit{Ann. of Math.}, \textbf{46} (1945), 695-707, DOI:10.2307/1969205.

\bibitem{Bo_Jacobson_1964} N. Jacobson, \textit{Structure of Rings}, Amer. Math. Soc., Providence (1964).
	
	
\bibitem{Bo_Lam_1991} T. Y. Lam, \textit{A First course in non-commutative rings},  GTM 131, Springer-Verlag, 1991.
	
\bibitem{Bo_Lennox_2004} J. C. Lennox and D. J. S. Robinson, \textit{The theory of infinite solvable groups}, Oxford, 2004.
	
\bibitem{Pa_LuMa_89} A. Lubotzky and A. Mann, Residually finite groups of finite rank, \textit{Math. Proc. Cambridge Philos. Soc} \textbf{106} (1989), 385-388, https://doi.org/10.1017/S0305004100068110.

\bibitem{Bo_LyPa_2001} R. C. Lyndon and P. E. Schupp, \textit{Combinatorial group theory}, Springer, 2001.

\bibitem{Pa_mal'cev_1940} A. I. Mal'cev, On isomorphic matrix representations of infinite groups of matrices (Russian), \textit{Mat. Sb.} \textbf{8} (1940), 405–422, \textit{Amer. Math. Soc. Transl.} \textbf{45} (1965), 1–18
	
\bibitem{Pa_mal'cev_1948} A. I. Mal'cev, On groups of finite rank, \textit{Math. Sborn.} \textbf {22} (1948) 350--352 (Russian).

\bibitem{Pa_Mclain_1959} D. H. Mclain, Finiteness conditions in locally solvable groups, \textit{J. London Math. Soc.} \textbf{34} (1959), 101--107,  DOI: 10.1112/jlms/s1-34.1.101.
	
\bibitem{Pa_Hirsch_1946} K. A. Hirsch, On infinite soluble groups (III), \textit{Proc. London Math. Soc.} \textbf{49} (1946), 184--194, DOI:10.1112/PLMS/S2-49.3.184.
	
\bibitem{Pa_nbh_17} N. K. Ngoc, M. H. Bien,  B. X. Hai, Free subgroups in almost subnormal subgroups of general skew linear groups, \textit{Algebra i Analiz} \textbf{28}:5 (2016) 220--235, translation in \textit{St. Peters. Math. J.} \textbf{28}:5 (2017), 707--717, https://doi.org/10.48550/arXiv.1602.03639.
	
\bibitem{Pa_Plotkin_1940} B.I. Plotkin, Radical groups, \textit{Math. Sborn.,} \textbf{37} (1940), 507--526 (Russian); Amer. Math. Soc. Transl., \textbf{17} (1961), 9--28. 
	
\bibitem{Pa_Plotkin_1958} B.I. Plotkin, Generalized solvable and generalized nilpotent groups, \textit{Uspehi Mat. Nauk.,} \textbf{13} (1958), 89--172.

\bibitem{Pa_Plotkin_2005} B.I. Plotkin, Notes on Engel groups and Engel elements in groups. Some generalizations, \textit{UDK 512544} (2005).
	
\bibitem{Pa_Schur_1904} I. Schur, Über die Darstellung der endlichen Gruppen durch gebrochene lineare Substitutionen, \textit{J. Reine Angew. Math.}, \textbf{127} (1904), 20--50.
	
\bibitem{Bo_SilberCoor_2010} T. C. Silberstein and M. Coornaert, \textit{Cellular Automata and Groups}, Springer-Verlag Berlin Heidelberg, 2010.

\bibitem{Bo_SilberBAdd_2021} T. C. Silberstein and M. D'Adderio, \textit{Topics in Groups and Geometry}, Springer Nature Switzerland AG, 2021.

\bibitem{Pa_ShWe_86} M. Shirvani and B. A. F. Wehrfritz, \textit{Skew Linear Groups}, Cambridge University Press, 1986.
	
\bibitem{Pa_Su_71} V. P. Shunkov, On locally finite groups of finite rank, \textit{Algebra and Logic.} \textbf{10} (1971), 127-142 (Russian).
	
\bibitem{Pa_SyTr_2001} Y. P. Sysak and A. Tresch, Groups with finite co-central rank, \textit{J. Group Theorey} \textbf{4} (2001), 325--340, https://doi.org/10.1515/jgth.2001.025.
	
\bibitem{Pa_Tr_2002} A. Tresch, Generalized soluble groups of finite co-central rank, \textit{Ph.D. thesis, Mainz}, 2002, http://ArchiMeD.uni-mainz.de/pub/2002/0130.
	
\bibitem{Pa_Tr_2004} A. Tresch, Hyper-abelian groups with finite co-central rank, \textit{J. Algebra} \textbf{276} (2004), 103--116, https://doi.org/10.1016/j.jalgebra.2003.03.001.

\bibitem{Zassenhaus_1938} H. Zassenhaus, Beweis eines satzes uber diskrete gruppen, \textit{Abh. Math. Sem. Univ. Hamburg.} \textbf{12} (1938), 289-312.


\bibitem{Zassenhaus_1969} H. Zassenhaus, On linear noetherian groups, \textit{J. Number Theory} \textbf{1} (1969), 70--89, https://doi.org/10.1016/0022-314X(69)90026-2.	

\end{thebibliography}
\end{document}